\documentclass[10pt,reqno]{amsart}
\usepackage{a4wide}
\usepackage[T1]{fontenc}
\usepackage{amssymb,amsmath,amsthm,mathtools}
\usepackage{mathrsfs} %
\usepackage{enumitem}
\usepackage[dvipsnames]{xcolor}
\usepackage{graphicx}
\usepackage{hyperref}
\usepackage{cleveref} %
\hypersetup{colorlinks=true, linkcolor=blue, citecolor=teal, urlcolor=cyan}
\usepackage{comment}
\usepackage{amsrefs} %

\newtheorem{theorem}{Theorem}[section]
\newtheorem{lemma}[theorem]{Lemma}

\newtheorem{proposition}[theorem]{Proposition}

\newtheorem*{claim*}{Claim}

\newcounter{maintheorem}

\theoremstyle{definition}
\newtheorem{definition}[theorem]{Definition}
\newtheorem{remark}[theorem]{Remark}

\numberwithin{equation}{section}
\makeatother

\newcommand{\X}{\mathrm{X}}
\newcommand{\R}{\mathbb{R}}

\newcommand{\N}{\mathbb{N}}

\renewcommand{\tilde}{\widetilde}

\newcommand{\di}{\mathsf{d}}
\newcommand{\de}{\mathrm{d}}
\newcommand{\mm}{\mathfrak{m}} %

\newcommand{\nchi}{{\raise.3ex\hbox{$\chi$}}}

\newcommand{\sfd}{{\sf d}}
\newcommand{\Lip}{{\rm Lip}}

\renewcommand{\phi}{\varphi}
\newcommand{\restr}[1]{\lower3pt\hbox{$|_{#1}$}}

\newcommand{\loc}{\mathsf{loc}}

\newcommand{\supp}{\mathop{\rm supp}\nolimits}

\newcommand{\lip}{{\rm lip}}
\newcommand{\Ch}{{\sf Ch}}
\newcommand{\dH}{{\dot{H}^1(\X)}}

\newcommand{\duH}{{H^{-1}(\X)}}

\DeclareMathOperator*{\argmin}{arg\,min}

\newcommand{\Xdm}{(\X,\sfd,\mm)}

\usepackage[colorinlistoftodos,textsize=tiny]{todonotes}

\usepackage{bclogo}

\title[Variational solutions for nonlinear diffusions]{Variational solutions for nonlinear diffusions: \\ a Hilbertian approach \`a la Br\'ezis}

\author[N.~De Ponti]{Nicolò De Ponti}
\author[M.~Muratori]{Matteo Muratori}
\address[N.~De Ponti and M. Muratori]{Politecnico di Milano, Dipartimento di Matematica, Piazza Leonardo da Vinci 32, 20133 Milano, Italy \smallskip}
\email[N.~De Ponti]{nicolo.deponti@polimi.it}
\email[M.~Muratori]{matteo.muratori@polimi.it}

\begin{document}
\begin{abstract}
Revisiting an approach originally developed by H.\ Br\'ezis on bounded Euclidean domains, we show that some nonlinear diffusion equations always admit a Hilbertian gradient-flow structure on non-parabolic Riemannian manifolds and, more generally, on infinitesimally Hilbertian metric measure spaces satisfying an appropriate local-to-global Poincar\'e inequality. The flow is generated by a convex integral functional defined on the dual of a suitable Sobolev space. In particular, our results ensure existence (and uniqueness in a certain class) of solutions to porous medium/fast diffusion equations on such spaces.
\end{abstract}
\maketitle

\section{Introduction}
The study of (nonlinear) diffusion equations has been a central theme in mathematical analysis and partial differential equations for several decades. Equations of the form 
\begin{equation}\label{eq: intro_nonlinear_diffusion}
   \frac{\de u}{\de t} = \Delta \beta(u) ,
\end{equation}
where $ \beta $ is a real non-decreasing function, encompass a vast array of physical and biological phenomena, ranging from flow in porous media to population dynamics and heat radiation. When $\beta$ is the identity function, \eqref{eq: intro_nonlinear_diffusion} reduces to the well-established heat equation (HE), whose linearity greatly simplifies the well-posedness analysis. For genuinely nonlinear functions $\beta$, the foundational theory for such equations---most notably the porous medium equation (PME) and the fast diffusion equation (FDE), corresponding to $ \beta(u)=\operatorname{sign}(u)|u|^m $ for $ m>1 $ and $ m\in (0,1) $, respectively---is more delicate and has been developed under suitable assumptions on $\beta$ and on the underlying space. We refer to the classical monograph by V\'azquez \cite{Vaz07} for a comprehensive overview.

A revolutionary perspective in the study of \eqref{eq: intro_nonlinear_diffusion} is its possible interpretation as a \emph{gradient flow}. Historically, two distinct and highly successful variational frameworks have been developed to capture the dissipative nature of the equation: the \emph{Hilbertian} and the  \emph{Wasserstein} gradient-flow approaches. The second one, pioneered by Jordan, Kinderlehrer, and Otto \cites{JKO98, Otto01}, emerged later and interprets \eqref{eq: intro_nonlinear_diffusion} as the (metric) gradient flow of a certain entropy functional with respect to the $2$-Wasserstein distance on the space of probability measures. This perspective heavily relies on \emph{optimal transport} theory and has been deeply analyzed, for instance, in the monographs \cites{AGSbook, Vil, ABS}. At least in the linear case, it has also proven incredibly useful in giving meaning to the notion of \emph{Ricci curvature lower bounds} in metric measure spaces that lack a smooth differentiable structure, see \cites{LV, Sturm, AGSriem}. However, the Wasserstein framework inherently restricts the study to \emph{non-negative} solutions with fixed mass; moreover, for porous-medium type equations it has been shown that the usual $2$-Wasserstein gradient-flow formulation \emph{fails} in the hyperbolic space, and more generally on negatively curved manifolds \cites{Sturm_nonlin,DMO}. 

In order to study unsigned solutions or to investigate \eqref{eq: intro_nonlinear_diffusion} on negatively curved spaces, it seems more convenient to resort to the first gradient-flow approach, the Hilbertian one. This by now classical formulation traces its roots to the linear semigroup theory developed in the late '40s by Hille and Yosida, which was subsequently extended to the nonlinear setting by Br\'ezis and Komura, see \cite{BreOp} and references therein. In their seminal works, they established that if $\mathcal{A}$ is a \emph{maximal monotone operator} (possibly multi-valued) defined on a dense domain of a Hilbert space, then the abstract Cauchy problem
\begin{equation}\label{eq: intro_A}
   \begin{cases} \frac{\de u}{\de t}+\mathcal{A}u \ni 0 \\
   u(0)=u_0
   \end{cases} 
\end{equation}
admits a unique solution, which is moreover endowed with powerful \emph{regularizing properties}. The advantage of this perspective lies in its flexibility and variational nature: when $\mathcal{A}$ is realized as the \emph{subdifferential} $\partial \mathcal{J}$ of a suitable convex and lower semicontinuous energy functional, equation \eqref{eq: intro_A} acts as a rigorous gradient-flow formulation for a wide class of nonlinear PDEs, including in particular equations of the form \eqref{eq: intro_nonlinear_diffusion}, as we will see next.

In the purely linear case, this Hilbertian perspective is well established not only on Riemannian manifolds, but even in the abstract setting of metric measure spaces, where the heat equation is fully characterized as the gradient flow of the \emph{Cheeger energy}---a non-smooth analogue of the Dirichlet energy---with respect to the $L^2$ geometry \cites{AGScalc}. In this regard, we also point out the very recent monograph \cite{GM}, where certain flows whose prototype is the evolution \emph{$p$-Laplace} equation are studied on metric measure spaces, still in the $L^2$ setting. Note, however, that such gradient flows do not include nonlinear diffusions of the form \eqref{eq: intro_nonlinear_diffusion} where, as we explain below, the appropriate Hilbert geometry shifts.

In a groundbreaking paper \cite{Bre} from 1971, Br\'ezis proved that in a bounded Euclidean domain $\Omega \subset \R^d$, with homogeneous Dirichlet boundary conditions, equation \eqref{eq: intro_nonlinear_diffusion} can be posed as the gradient flow of the convex energy 
\begin{equation}\label{eq: intro_J}
    \mathcal{J}(u) \coloneqq \int_{\Omega} j(u) \, \de x, \qquad \text{where } j'(r) = \beta(r),
\end{equation}
with respect to the \emph{dual Sobolev space} $H^{-1}(\Omega)$. Nevertheless, beyond the setting of bounded Euclidean domains, relatively few results are available. While specific adaptations exist---such as in \cite{BGV}, which tackles the fast diffusion equation on \emph{Cartan-Hadamard} manifolds---a general theory for spaces with \emph{infinite volume} is largely missing. The primary goal of the present paper is to fill this gap by establishing the Br\'ezis $H^{-1}$ gradient-flow theory for nonlinear diffusions in the setting of (non-compact) metric measure spaces $\Xdm$.

Moving from bounded Euclidean domains to unbounded metric measure spaces brings about several functional-analytic challenges. In Br\'ezis's original work, the boundedness of the domain allows for the use of the standard Gelfand triple $H^1_0(\Omega) \hookrightarrow L^2(\Omega) \hookrightarrow H^{-1}(\Omega)$, where the Laplacian operator yields the canonical isomorphism between the Hilbert space $H^1_0(\Omega)$ and its dual $H^{-1}(\Omega)$. Moreover, a crucial fact is that the energy functional \eqref{eq: intro_J} is coercive in $ L^1(\Omega)$. However, on a general non-compact metric measure space $\X$ the classical Sobolev space $H^1(\X)$ and its dual are inadequate to capture the ``boundary conditions'' at infinity required to invert the Laplacian, and the coercivity of $ \mathcal{J} $ in $ L^1(\X) $ fails in general.

In order to overcome these technical obstructions, we introduce the \emph{homogeneous Sobolev space} $\dH$. Specifically, we define it in Definition \ref{def: dH} via a suitable completion of Lipschitz functions with bounded support, taken with respect to the \emph{minimal weak upper gradient} norm. The main difficulty here is that $\dH$ does not embed globally into $L^2(\X)$. To establish a rigorous duality framework, we thus assume that the space $\X$ satisfies a \emph{local-to-global Poincar\'e inequality}, as stated in Definition \ref{def: locglobPoin}. This geometric assumption---which is equivalent to the \emph{non-parabolicity} property on Riemannian manifolds (see Remark \ref{rem: non-par})---allows us to construct a weighted space $L^2(\X, \mu)$ that acts as a continuous pivot; in particular, it enables us to prove that the natural domain $\mathcal{D}(\mathcal{J}) \coloneqq \{u\in \duH \cap L^1_{\loc}(\X) : \, j(u)\in L^1(\X)\}$ of our energy functional \eqref{eq: intro_J} is dense in $\duH$.

Under the additional hypothesis that the metric measure space is \emph{infinitesimally Hilbertian}---which ensures that $\dH$ is indeed a Hilbert space---we can still construct the duality pairing via the Laplacian operator $-\mathbf{\Delta}:\dH\to\duH$. Furthermore, upon making suitable assumptions on the nonlinearity $j$, we are able to characterize the subdifferential of the functional $\mathcal{J}$, thereby yielding the maximal monotone operator $ \mathcal{A}u = -\mathbf{\Delta}(j'(u)) $ needed to apply the Br\'ezis-Komura theory. This will lead us to the following main theorem, which we state here in an informal way, deferring the precise result to Section \ref{sec:GF} (see Theorem \ref{thm: gradient_flow}).

\begin{theorem}[Informal statement]
Let $\Xdm$ be an infinitesimally Hilbertian metric measure space that satisfies a local-to-global Poincar\'e inequality. Let $j:\R \to [0,+\infty)$ be a $ C^1(\R) $, strictly convex, and superlinear function such that $j(0)=j'(0)=0$. Then, for every initial datum $u_0 \in H^{-1}(\X)$, there exists a unique continuous and a.e.~differentiable curve $t \mapsto u(t) \in H^{-1}(\X)$ solving the Cauchy problem
\begin{equation*}
    \begin{cases}
        \displaystyle \frac{\de u}{\de t}(t) = \mathbf{\Delta} \! \left(j'(u(t))\right) \quad \text{for a.e. } t>0 , \\
        u(0) = u_0.
    \end{cases}
\end{equation*}
\end{theorem}

While our approach is inspired by the strategy developed in \cite{Bre}---see specifically Examples 3 and 7 there---we stress that working in the abstract setting of metric measure spaces, without imposing any local compactness or doubling assumption, introduces many additional technical difficulties. For instance, we cannot rely on the Rellich-Kondrachov compact embedding, which plays a key role in \cite{Bre}*{Proof of Theorem 17}. Instead, our proof completely bypasses any compact embedding theorems for Sobolev spaces by exploiting the structural hypotheses on the nonlinearity $j$.

\smallskip 
\noindent\textbf{Paper structure.} Section \ref{sec:prel} provides the necessary functional-analytic preliminaries and tools needed to work on metric measure spaces. In particular, by exploiting the local-to-global Poincar\'e inequality, we rigorously define the homogeneous Sobolev space $\dH$, prove its completeness, and establish the density of $L^1_{\loc}(\X)$ functions in the abstract dual space $\duH$. In Section \ref{sec:GF}, we introduce the integral functional $\mathcal{J}$ on $ H^{-1}(\X) $, prove its crucial convexity and lower-semicontinuity properties, and characterize its subdifferential, culminating in the proof of the maximal monotonicity of the diffusion operator $ -\mathbf{\Delta}(j'(u)) $ and the generation of the associated gradient flow. Finally, in Section \ref{note}, we briefly discuss some connections with \cite{AMS} and possible extensions to frameworks that do not fit into our results.

\section{Construction of the functional setting}\label{sec:prel}

The purpose of this section is to provide an introduction to the metric-measure ambient space where \eqref{eq: intro_nonlinear_diffusion} is posed, and to set up a class of functional spaces that will be key to its Hilbertian gradient-flow interpretation. 

\subsection{Ambient space and functional-analytic preliminaries}
Let $\Xdm$ be a metric measure space, i.e., a triple such that $(\X,\di)$ is a complete and separable metric space and $\mm$ is a non-negative Radon measure satisfying $\mm(B_r(x))< + \infty$ for every $x\in \X$ and $r>0$ (that is $ \mm $ is {locally finite}), where $B_r(x)$ denotes the open ball of radius $r$ and center $x$. From here on these properties will be taken for granted.

We denote by $L^0(\X,\mm)$ the space of all Borel functions $u:\X \to \R$ up to $\mm$-a.e.\ identification, namely the space of all measurable real functions on $ \X $ endowed with the Borel $\sigma$-algebra, quotiented w.r.t.\ the $\mm$-a.e.\ equality relation. For a function $u \in L^0(\X,\mm)$ we define its \emph{essential support} $\supp(u)$ as the smallest closed set $C$ such that $u=0$ $\mm$-a.e.\ in $\X\setminus C$. Given $p\in [1,\infty]$, we use the standard notation $L^p(\X,\mm)$ for the subspace of $ L^0(\X,\mm) $ formed by Lebesgue $p$-integrable functions on $\X$, and $L^p_{\loc}(\X,\mm)$ for the subspace of functions $u\in L^0(\X,\mm)$ such that $u \, \chi_B \in L^p(\X,\mm)$ for any $B\subset \X$ bounded Borel set, where $ \chi_B $ is the indicator function of $B$. For brevity, whenever no ambiguity occurs, the same function spaces will also be denoted by $L^p(\X)$ and $L^p_{\loc}(\X)$, respectively. 

We let $C([0,1],\X) $ denote the set of continuous functions from $[0,1]$ to $(\X,\di)$, and for a curve $\gamma\in C([0,1],\X)$ we will adopt the notation $\gamma_s \coloneqq \gamma(s)$, $ s\in [0,1]$. We say that $\gamma \in C([0,1], \X)$ belongs to the class $AC^2([0,1], \X)$ if there exists a non-negative function $G \in L^2([0,1])$ such that
\begin{equation*}\label{distC}
        \di(\gamma_s,\gamma_t) \le \int_s^t G(r) \, \de r \quad \forall s,t \in [0,1] : \; s<t.
\end{equation*} 
We use the symbol $\Lip_{bs}(\X)$ for the space of real Lipschitz functions on $\X$ with \emph{bounded support}. Let us recall that the asymptotic Lipschitz constant $\lip_a(\phi)(x)$ of a function $\phi\in \Lip_{bs}(\X)$ at a point $x\in \X$ is defined as
$$ \lip_a(\phi)(x) \coloneqq \begin{cases} 0 &\mbox{ if } x \mbox{ is isolated, }\\  
\displaystyle \limsup_{y,z\to x}\frac{|\phi(y)-\phi(z)|}{\di(y,z)} &\mbox{ otherwise. }
\end{cases}
$$
It is plain that $ \lip_a(\phi) \le L $, where $ L $ is the global Lipschitz constant of $\phi$ (in which case we say that $ \phi $ is $L$-Lipschitz). Note that for every $\alpha,\beta\in \R$ we have the pointwise inequality
$$
\lip_a(\alpha \phi+\beta \psi)\le |\alpha| \, \lip_a(\phi)+|\beta| \, \lip_a(\psi) \qquad \forall \phi,\psi\in \Lip_{bs}(\X) .
$$

Throughout, we tacitly mean that a property holds \emph{locally} if it is satisfied on all \emph{bounded} Borel sets of $\X$. 
\begin{lemma}\label{lem: Lip dense L2}
If $\mu$ is a locally finite non-negative Borel measure over $\X$, then $\Lip_{bs}(\X)$ is dense in $L^2(\X,\mu)$.
\end{lemma}
\begin{proof}
    Let $f \in L^2(\X, \mu)$. Fix $\varepsilon >0$ and a point $x_0 \in \X$, and set $B_n \equiv B_n(x_0)$, $ n \in \N \setminus \{ 0,1 \} $. Define the truncated functions $f_n \coloneqq f \, \chi_{B_n}$. Since $f \in L^2(\X,\mu)$, the dominated convergence theorem guarantees that $f_n \to f$ in $L^2(\X,\mu)$ as $n \to \infty$. Thus, we can find an index $ N \in \N $ such that $ \left\|f - f_N \right\|_{L^2(\X,\mu)} < \varepsilon/3$. 

    Since the function $f_N$ belongs to $L^2(\X,\mu)$ and is supported on the bounded set $B_N$, there exists a simple function $ \mathsf{s} = \sum_{i=1}^m a_i \, \chi_{A_i}$ supported on $B_N$ such that $\|f_N - \mathsf{s} \|_{L^2(\X,\mu)} < \varepsilon/3$. 
    It now suffices to find $\phi\in \Lip_{bs}(\X)$ such that $\| \mathsf{s} -\phi\|_{L^2(\X,\mu)} < \varepsilon/3$ to conclude the proof. Still by virtue of the triangle inequality and the definition of $ \mathsf{s} $, it is enough to be able to approximate in $ L^2(\X,\mu) $ the indicator function $\chi_A$ of an arbitrary Borel set $A \subset B_N$ by functions in $\Lip_{bs}(\X)$. Due to the interior regularity of $\mu$, we may suppose without loss of generality that $A$ is closed. We then define the sequence of functions
    $$
    \phi_n(x) \coloneqq \max\{0, 1 - n \, \di(x, A)\},
    $$
    noticing that $(\phi_n)\subset \Lip_{bs}(\X)$ since each $\phi_n$ is $n$-Lipschitz with support contained in the set
    $$
    \left\{x\in \X: \; \di(x,A)\le\tfrac{1}{n} \right\}\subset B_{N+1} \qquad \forall n \in \N \setminus\{0\}.
    $$
    Because $A$ is closed, as $n\to \infty$ we have $\phi_n(x) \to 1$ if $x \in A$ and $\phi_n(x) \to 0$ if $x \notin A$. Hence, it follows that $\phi_n \to \chi_A$ pointwise everywhere, and by the dominated convergence theorem we can conclude that $\phi_n \to \chi_A$ in $L^2(\X,\mu)$ as $n \to \infty$.
\end{proof}

We now present some definitions useful to introduce the notion of ``modulus of the gradient'' of a function $u\in L^0(\X)$, referring, e.g., to \cites{AGScalc,Gig,GiPa} for a more in-depth discussion. 
 
\begin{definition}[Test plans]
Given a probability measure $\pi$ on $C([0,1],\X)$, we say that $\pi$ has \emph{bounded compression} if there exists a constant $K>0$ such that for all $t\in[0,1]$ it holds $(e_t)_{\#}\pi \le K  \mm$, where $e_t$ is the evaluation map given by $e_t(\gamma) \coloneqq \gamma_t$.
Furthermore, the measure $\pi$ is said to be a \emph{test plan} if it has bounded compression, it is concentrated on $ \mathcal{Y} \coloneqq AC^2([0,1], \X)$, and
$$ \int_{\mathcal{Y}} \int_0^1|\dot{\gamma}_t|^2 \; \de t \, \de \pi(\gamma)< +\infty,$$
where $\left|\dot{\gamma}_t\right|$ is the metric speed of the curve $\gamma$ (see \cite{AGScalc}*{Subsection 2.2}).
\end{definition}

The next definition introduces a Sobolev class on $\X$, extending to a possibly non-smooth setting the familiar idea of functions with a square-integrable gradient.

\begin{definition}[Sobolev class]
We say that a function $u\in L^0(\X)$ belongs to the Sobolev class $S^2\Xdm \equiv S^2(\X)$ if there exists a non-negative function $V\in L^2(\X)$ such that for all test plans $\pi$ it holds
$$\int_{\mathcal{Y}}  \left|u(\gamma_1)-u(\gamma_0)\right| \de \pi(\gamma) \le \int_{\mathcal{Y}} \int_0^1 V(\gamma_t) \, |\dot{\gamma}_t| \; \de t \, \de \pi(\gamma),$$
where $ \mathcal{Y} \coloneqq AC^2([0,1], \X)$.
In this case, the function $V$ is called a \emph{weak upper gradient} of $u$.
\end{definition}

It is possible to prove that among all weak upper gradients of $ u \in S^2(\X) $ there exists a minimal function $ W \in L^2(\X) $, in the pointwise $\mm$-a.e.\ sense, which is called the \emph{minimal weak upper gradient} and is usually denoted by $|Du| $. Such a function enjoys the following key properties:
\begin{itemize}
\item \textbf{Lower semicontinuity:} Let $(u_n) \subset S^2(\X)$ and $u \in L^0(\X)$ be such that $u_n \to u$ pointwise $\mm$-a.e.\ as $n \to \infty$. Suppose in addition that $(|Du_n|)$ converges to some $V \in L^2(\X)$ weakly in $L^2(\X)$. Then $u \in S^2(\X)$ and $|Du| \le V$.

\smallskip 
\item \textbf{Vector space and algebra structure:} $S^2(\X)$ is a vector space and
\begin{equation*}\label{vector structure}
|D(\alpha u)|=|\alpha||Du|, \quad |D(u + v)| \le |Du| + |Dv|, \qquad \forall u, v \in S^2(\X), \; \forall \alpha \in \mathbb{R}. 
\end{equation*}
Moreover, $S^2(\X) \cap L^\infty(\X)$ is an algebra and
\begin{equation*}
|D(uv)| \le |u||Dv| + |v||Du| \qquad \forall u, v \in S^2(\X) \cap L^\infty(\X). 
\end{equation*}

\smallskip 
\item \textbf{Locality:} The minimal weak upper gradient is local in the following sense:
\begin{equation*}
|Du| = |Dv| \quad \mm\text{-a.e.\ on } \{u = v\} \qquad \forall u, v \in S^2(\X). 
\end{equation*}
In particular, $ |D u| = 0 $ $\mm$-a.e.\ on each level set of $u$.

\smallskip
\item \textbf{Chain rule:} For every $u \in S^2(\X)$, $I \subset \mathbb{R}$ open such that $\mathfrak{m}(u^{-1}\!\left(\mathbb{R} \setminus I)\right) = 0$ and $ \omega : I \to \mathbb{R}$ Lipschitz, we have $\omega \circ u \in S^2(\X)$ and
\begin{equation*}
|D(\omega \circ u)| = \left|\omega'(u)\right|  |Du| \qquad \mm\text{-a.e..}
\end{equation*}

\smallskip 
\item \textbf{Comparison with $ \boldsymbol{\lip_a} $:} For every function $\phi\in \Lip_{bs}(\X)$ it holds $|D\phi|\le \lip_a(\phi)$, so that $\Lip_{bs}(\X)\subset S^2(\X)$. 
\end{itemize}

\begin{remark}[Smooth manifolds]
We recall that the notion of minimal weak upper gradient is compatible with the smooth setting in the following sense. If $\Xdm$ is a smooth Riemannian manifold, then $u \in L^1_{\loc}(\X)$ belongs to $S^2(\X)$ if and only if its distributional differential $Du$ is an $L^2(\X)$ covector field, and in this case the pointwise norm of $Du$ coincides $\mm$-a.e.\ with $|Du|$.
\end{remark}

Next, we introduce the \emph{Cheeger energy}, i.e., the functional $\Ch:L^2_{\loc}(\X)\to [0,+\infty]$ defined as
\begin{equation}\label{cheeger}
\Ch(u) \coloneqq 
\begin{cases} 
\frac{1}{2}\int_{\X}|Du|^2 \, \de\mm \quad &\textrm{if } u\in S^2(\X),\\
+\infty &\textrm{otherwise}.
\end{cases}
\end{equation}
We emphasize that we have set $ \Ch $ as a functional over $L^2_{\loc}(\X)$, rather than $L^2(\X)$ as is more customary in the literature. For this reason, we provide a complete proof of its lower semicontinuity.

\begin{lemma}\label{low-cheeg}
The Cheeger energy is lower semicontinuous in $L^2_{\loc}(\X)$. 
\end{lemma}
\begin{proof}
    Let $(u_n) \subset L^2_{\loc}(\X)$ be a sequence such that $u_n \to u$ in $L^2_{\loc}(\X)$ as $n \to \infty$, that is, $u_n \to u$ in $ L^2(B_r(x_0)) $ for any $ x_0 \in \X $ and all $ r>0 $. Let $L \coloneqq \liminf_{n \to \infty} \Ch(u_n)$, so that we have to prove the inequality $\Ch(u)\le L$. In particular, we may assume w.l.o.g.\ that $L < +\infty$. Up to extracting a subsequence (which we do not relabel), we can further assume that $\lim_{n \to \infty} \Ch(u_n) = L$ and that $(u_n)\subset S^2(\X)$.

By the definition of Cheeger energy, the sequence of minimal weak upper gradients $(|Du_n|)$ satisfies
\[
\sup_{n \in \N} \, \frac{1}{2} \int_{\X} |Du_n|^2 \, \de\mm < +\infty,
\]
hence there exists $V \in L^2(\X)$ such that, up to extracting a further subsequence, $(|Du_n|)$ converges weakly to $V$ in $L^2(\X)$. Because $u_n \to u$ in $L^2_{\loc}(\X)$, via a standard diagonal argument we may pass to yet another subsequence to obtain $u_n \to u$ pointwise $\mm$-a.e.\ as $n \to \infty$. Thanks to the lower semicontinuity property of the minimal weak upper gradient w.r.t.\ pointwise convergence, we deduce that $u \in S^2(\X)$ and $|Du| \le V$.

Finally, using the weak lower semicontinuity of the $L^2(\X)$ norm we can compute the Cheeger energy of $u$ obtaining
\[
\Ch(u) = \frac{1}{2}\int_{\X} |Du|^2 \, \de\mm \le \frac{1}{2}\int_{\X} V^2 \, \de\mm \le \liminf_{n \to \infty} \frac{1}{2}\int_{\X} |Du_n|^2 \, \de\mm = L,
\]
which is the desired inequality.
\end{proof}

\subsection{The homogeneous Sobolev space and its properties}
We are now ready to introduce both the classical and the \emph{homogeneous} Sobolev spaces.
\begin{definition}[The classical Sobolev space]
We define the Sobolev space $H^1\Xdm \equiv H^1(\X)$ as the set $ S^2(\X) \cap L^2(\X)$.
It is well known that $H^1(\X)$ is always a Banach space when endowed with the norm
$$\|u\|_{H^1} \coloneqq \sqrt{\|u\|^2_{L^2}+2 \Ch(u)} \qquad \forall u \in H^1(\X) ,$$
see, e.g., \cite{Gig}.
\end{definition}

\begin{definition}[The homogeneous Sobolev space]\label{def: dH}
We define the homogeneous Sobolev space $\dot{H}^1\Xdm \equiv \dH$ as the set of all functions $u\in S^2(\X) \cap  L^2_{\loc}(\X) $ such that there exists $(\phi_n)\subset \Lip_{bs}(\X)$ converging to $u$ in $L^2_{\loc}(\X)$ which satisfies $ |D(\phi_n-u)| \to 0 $ in $ L^2(\X) $. 
\end{definition}
Although it is not a property that we will use directly, it turns out that $\dH$ is always a \emph{larger space} than $ H^1(\X) $ (we refer to the discussion below Proposition \ref{prop: dH Hilbert}), at least under the infinitesimal Hilbertian property introduced in Subsection \ref{inf:hil}. As concerns the very definition of homogeneous Sobolev spaces, we refer the reader to \cite{MV}*{Subsection 2.2} for an analogous construction on Riemannian manifolds. Similar notions have also been explored in the literature on metric measure spaces (see, e.g., \cites{GiPaDiff,Sh}). Determining the general relationship between these spaces is an interesting problem, which we do not address further here. 

In order to have good functional-analytic properties of $\dH$ at our disposal, the following assumption will be crucial.

\begin{definition}[Local-to-global Poincar\'e inequality]\label{def: locglobPoin}
We say that $\Xdm$ satisfies a local-to-global Poincar\'e inequality if, for some $ x_0 \in \X $ and every $r>0$, there exists a constant $C_r>0$ such that
\begin{equation}\label{eq: locglobPoin}
    \int_{B_r(x_0)} u^2 \, \de\mm\le C_r \int_{\X}|Du|^2 \, \de\mm \qquad \forall u\in \dH.
\end{equation}
Given the definition of $ \dH $, it is plain that it is enough to require the validity of \eqref{eq: locglobPoin} in $ \Lip_{bs}(\X) $. Moreover, up to modifying $C_r$, we could replace $ B_r(x_0) $ with arbitrary bounded Borel sets.
\end{definition}

We say that a non-negative Borel measure $\mu$ over $ \X $ is \emph{locally equivalent} to $\mm$ if for every bounded Borel set $B\subset\X$ there exist constants $0<c_1\le c_2$ such that $c_1\mm\le\mu\le c_2\mm$ on $B$. 

\begin{proposition}[A Hardy-type inequality] \label{lem: from ltgP to L2mu}
If $\Xdm$ satisfies a local-to-global Poincar\'e inequality, then there exists a non-negative Borel measure $\mu$, locally equivalent to $\mm$, such that
\begin{equation*}
    \int_{\X}u^2 \, \de\mu \le \int_{\X} |Du|^2 \, \de \mm \qquad \forall u\in \dH .
\end{equation*}
\end{proposition}
\begin{proof}
   For every $k\in \N$, following the same notations as in Definition \ref{def: locglobPoin}, we let $ \mathfrak C_k \coloneqq C_{2^{k}}$ and define the sets $(A_k)\subset\X$ as 
    $$A_0\coloneqq B_{1}(x_0), \qquad A_k\coloneqq B_{2^{k}}(x_0)\setminus {B_{2^{k-1}}(x_0)} \quad  \textrm{for } k \ge 1.$$
    By the validity of the local-to-global Poincar\'e inequality, we have
    $$
    \frac{1}{\mathfrak{C}_k}\int_{A_k} u^2 \, \de\mm\le \int_{\X}|Du|^2 \, \de\mm \qquad \forall u\in \dH.
    $$
    Therefore, upon setting 
    \begin{equation}\label{rho}
    \mu\coloneqq \rho\mm , \qquad \rho\coloneqq \sum_{k=0}^{\infty}\frac{1}{2^{k+1}\mathfrak{C}_k} \, \chi_{A_k},
    \end{equation}
    we obtain
    $$ 
    \int_{\X}u^2 \, \de\mu=\sum_{k=0}^{\infty}\frac{1}{2^{k+1}\mathfrak{C}_k}\int_{A_k} u^2 \, \de \mm \le \sum_{k=0}^{\infty} \frac{1}{2^{k+1}}\int_{\X}|Du|^2 \, \de\mm = \int_{\X}|Du|^2 \, \de\mm \qquad \forall u\in \dH.
    $$
    From \eqref{rho} it is readily seen that $\mu$ is locally equivalent to $\mm$, which concludes the proof.
\end{proof}

\begin{remark}[Hardy-type inequalities and non-parabolicity]\label{rem: non-par}
If $ \Xdm $ is a complete and non-compact Riemannian manifold, it is well known that the validity of a Hardy-type inequality such as the one in Proposition \ref{lem: from ltgP to L2mu} is {equivalent} to the \emph{non-parabolicity} of $\X$, that is, the existence of a positive Green's function for the Laplace-Beltrami operator. For more details, see \cite{Car} and the references therein; in particular, it is observed  that this property is precisely equivalent to the fact that the Sobolev space $ \dH $ can be seen as the completion of $ C^\infty_c(\X) $ w.r.t.\ the $ L^2(\X) $ norm of the gradient (in this regard see the next Proposition). For a recent characterization of \emph{parabolicity} in the discrete graph setting, we refer to \cite{KLW}*{Theorem 6.1}; note that, with a probabilistic viewpoint, such a property is also known as \emph{recurrence}.
\end{remark}

\begin{proposition}[The homogeneous Sobolev space is Banach]\label{prop: dH Banach}
Let $\Xdm$ be a metric measure space that satisfies a local-to-global Poincar\'e inequality. Then $\dH$ is a Banach space when endowed with the norm
\begin{equation*}\label{def: norm dotH}
    \|u\|_{\dot{H}^1}\coloneqq \sqrt{\int_{\X}|Du|^2\, \de \mm} \qquad \forall u\in \dH .
\end{equation*}
Moreover, $ \Lip_{bs}(\X) $ is dense in $ \dH $.
\end{proposition}
\begin{proof}
We start by noticing that $\dH$ is actually a vector space. Indeed, if $u,v\in \dH$, then $\alpha u+\beta v\in S^2(\X) \cap  L^2_{\loc}(\X) $ for all $\alpha,\beta\in\R$ owing to the vector structures of $ S^2(\X) $ and $L^2_{\loc}(\X)$. Furthermore, denoting by $(\phi_n),(\psi_n)\subset \Lip_{bs}(\X)$ the sequences converging to $u$ and $v$ in $L^2_{\loc}(\X)$, respectively, such that $|D(\phi_n-u)|\to 0$ and $|D(\psi_n-v)|\to 0$ in $L^2(\X)$, we have 
$$
\Lip_{bs}(\X) \ni \alpha \phi_n+\beta \psi_n \to \alpha u+\beta v \qquad \textrm{in } L^2_{\loc}(\X)
$$
and 
$$
0\le |D(\alpha \phi_n+\beta \psi_n-\alpha u -\beta v)|\le |\alpha||D(\phi_n-u)|+|\beta||D(\psi_n-v)|\to 0 \qquad \textrm{in } L^2(\X)
$$
as $ n \to \infty$, showing that $\alpha u+\beta v\in \dH$.

It is clear that $\|\cdot\|_{\dot{H}^1}$ is absolutely $1$-homogeneous and satisfies the triangle inequality, by the analogous properties of the minimal weak upper gradient. Moreover, if $\|u\|_{\dot{H}^1}=0$ we deduce that $|Du|=0$ $\mm$-a.e., and thanks to \eqref{eq: locglobPoin} this implies in turn that $u=0$ $\mm$-a.e., ensuring that $\|\cdot\|_{\dot{H}^1}$ is indeed a norm on $\dH$. 

Next, we need to show that $\big(\dH,\|\cdot\|_{\dot{H}^1} \big)$ is complete. To this end, let $(u_n)\subset \dH$ be a Cauchy sequence. Still from \eqref{eq: locglobPoin} we can deduce that the same sequence  is also Cauchy in $L^2_{\loc}(\X)$, hence it converges in $L^2_{\loc}(\X)$ to some function $u\in L^2_{\loc}(\X)$. Because $ ( \Ch(u_n) ) $ is bounded, Lemma \ref{low-cheeg} ensures that $ u \in S^2(\X) $. 
Still from the Cauchy property, given any $\varepsilon>0$ there exists $ N \in \N$ such that 
\[
\int_{\X} \left|D\!\left(u_{n}-u_{m}\right)\right |^2 \de\mm = \left\| u_{n}-u_{m} \right\|^2_{\dot{H}^1}  \le \varepsilon \qquad \forall m,n>N.
\]
Since $u_{n}-u_{m}\to u_{n}-u$ in $L^2_{\loc}(\X)$ as $ m \to \infty $, by using again Lemma \ref{low-cheeg} we obtain
$$
\int_{\X}|D(u_{n}-u)|^2 \, \de\mm \le \liminf_{m\to \infty}\int_{\X}|D(u_{n}-u_{m})|^2 \, \de\mm \le \varepsilon \qquad \forall n>N,
$$
which, due to the arbitrariness of $  \varepsilon $, proves that $(u_{n})$ does converge to $u$ with respect to $\|\cdot\|_{\dot{H}^1}$. 

We are only left with showing that $u\in \dH$. Since each $u_n \in \dH$, by definition, there exists a sequence $(\phi_{k,n})_{k} \subset \Lip_{bs}(\X)$ such that $\phi_{k,n} \to u_n$ in $L^2_{\loc}(\X)$ and $|D(\phi_{k,n}-u_n)|\to 0$ in $L^2(\X)$ as $k \to \infty$. Fix a reference point $x_0 \in \X$ and set $ B_n := B_n(x_0) $. Through a standard diagonal-extraction argument, for each $n \in \mathbb{N} \setminus \{ 0 \} $ we can choose a sufficiently large index $k(n)$ such that
$$
\| \psi_n - u_n \|_{L^2(B_n)} \le \frac{1}{n} \qquad \text{and} \qquad \big\| |D(\psi_n-u_n)| \big\|_{L^2(\X)} \le \frac{1}{n},
$$
where we set $\psi_n \coloneqq \phi_{k(n),n} \in \Lip_{bs}(\X)$. 
Let us verify that $(\psi_n)$ converges to $u$ in the required senses. For any bounded Borel set $A$, we have $ A \subset B_n $ for all $ n $ large enough, so that 
$$
\| \psi_n - u \|_{L^2(A)} \le \| \psi_n - u_n \|_{L^2(B_n)} + \| u_n - u \|_{L^2(A)} \le \frac{1}{n} + \| u_n -u \|_{L^2(A)} \underset{n \to \infty}{\longrightarrow} 0 .
$$
Given the arbitrariness of $A$, it follows that $\psi_n \to u$ in $L^2_{\loc}(\X)$. Similarly, for the minimal weak upper gradient, it holds
\begin{align*} 
\big\| |D(\psi_n-u)| \big\|_{L^2(\X)} \le & \, \big \| |D(\psi_n-u_n)| \big\|_{L^2(\X)} +  \big\| |D(u_n-u)| \big\|_{L^2(\X)} \\
\le & \,  \frac{1}{n} + \big\| |D(u_n-u)| \big\|_{L^2(\X)} \underset{n \to \infty}{\longrightarrow} 0 .
\end{align*}
Hence $ u \in \dH $, and this concludes the proof of completeness for $ \dH $.

Finally, let us establish that $\Lip_{bs}(\X) $ is densely included in $\dH$. We have already observed that $ \Lip_{bs}(\X) \subset S^2(\X) $, whereas $ \Lip_{bs}(\X) \subset L^2(\X) $ as a consequence of the local finiteness of $ \mm $. By the definition of $ \dH $, it is then plain that $ \Lip_{bs}(\X) \subset \dH $.
It remains to show that $\Lip_{bs}(\X)$ is dense. To this end, given any $u\in \dH$ and the same approximating sequence $(\phi_n)\subset \Lip_{bs}(\X)$ as in Definition \ref{def: dH}, it is enough to observe that $ | D(\varphi_n-u) | \to 0 $ in $ L^2(\X) $ is equivalent to $ \| \varphi_n -u \|_{\dot{H}^1} \to 0 $.
\end{proof}

\subsection{Infinitesimal Hilbertianity and consequences}\label{inf:hil}
We now make the additional assumption that $ \Xdm $ is an \emph{infinitesimally Hilbertian} metric measure space, in a sense to be specified in the definition below. Again, for the background material on this notion we refer to \cite{Gig}.

\begin{definition}[Infinitesimal Hilbertianity]\label{def: infHilb}
We say that $\Xdm$ is infinitesimally Hilbertian if the following parallelogram identity holds:
 \begin{equation}\label{par-id}
     \int_{\X}|D(u+v)|^2 \, \de \mm + \int_{\X}|D(u-v)|^2 \, \de\mm=2\int_{\X}|Du|^2 \, \de\mm+2\int_{\X}|Dv|^2 \, \de\mm \qquad \forall u,v \in S^2(\X).
 \end{equation}  
\end{definition}

In such a space, we can give a notion of \emph{scalar product between gradients} of functions $u,v \in S^2(\X)$ by setting
\begin{equation*}\label{eq:def scalar}
    L^1(\X)\ni \nabla u\cdot \nabla v\coloneqq \frac12 \left(|D(u+v)|^2-|Du|^2-|Dv|^2\right).
\end{equation*}
It can be proved that this product is pointwise bilinear and satisfies, for all $ u,v \in S^2(\X)  $, the ``Cauchy-Schwarz'' inequality
\begin{equation*}\label{eq:C-S}
|\nabla u\cdot \nabla v|\le |Du||Dv| \qquad \mm\text{-a.e.,}
\end{equation*}
see \cite{Gig}*{Subsection 4.3}.

Endowing $\Xdm$ with the infinitesimal Hilbertian property makes $\dot{H}^1\Xdm$ a \emph{Hilbert space}.
\begin{proposition}[The homogeneous Sobolev space is Hilbert]\label{prop: dH Hilbert}
Let $\Xdm$ be an infinitesimally Hilbertian metric measure space that satisfies a local-to-global Poincar\'e inequality. Then $\dot{H}^1\Xdm$ is a Hilbert space when endowed with the scalar product
\begin{equation}\label{def: scalprod dotH}
    \langle u,v\rangle\coloneqq \int_{\X}\nabla u\cdot \nabla v\, \de \mm \qquad \forall u,v\in \dot{H}^1\Xdm.
\end{equation}
Moreover, $ \Lip_{bs}(\X) $ is dense in $ \dot{H}^1\Xdm $.
\end{proposition}
\begin{proof}
It is a direct consequence of Proposition \ref{prop: dH Banach}, which ensures that $\dH $ is Banach, and \eqref{par-id}, which applied to arbitrary $ u,v \in \dH $ guarantees that the norm $ \|\cdot \|_{\dot{H}^1} $ complies with the parallelogram identity, making \eqref{def: scalprod dotH} a scalar product that induces it.
\end{proof}

As is well known, under \eqref{par-id}, the classical Sobolev space $H^1(\X)$ is also Hilbert, with $\Lip_{bs}(\X)$ as a dense subspace. This latter fact is a consequence of the density \emph{in energy} of Lipschitz functions, see \cites{AGSdens, Erik}, which is equivalent to the classical density in infinitesimally Hilbertian spaces, as we show next. Therefore, we can assert that the inclusion $ H^1(\X) \subset \dH  $ always holds (and it is not difficult to exhibit even one-dimensional examples where it becomes strict).

\begin{remark}[An alternative definition of the homogeneous Sobolev space]\label{rem: different definitions Sob}
Once the infinitesimal Hilbertianity is imposed, in Definition \ref{def: dH} one can equivalently replace the request $ |D(\phi_n-u)| \to 0 $ in $ L^2(\X) $ with $ |D\phi_n| \to |Du|$ in $L^2(\X)$ (convergence of the Cheeger energy), which might be easier to check. Indeed, a direction easily follows from the inequality
\begin{equation*}
    \int_{\X}\big| \left|D\phi_n\right|-|Du|\big|^2 \, \de\mm\le \int_{\X}|D(\phi_n-u)|^2 \, \de\mm,
\end{equation*}
which actually holds regardless of the infinitesimal Hilbertianity. As for the other direction, we note that 
\begin{align*}
    0&\le\limsup_{n \to \infty}\int_{\X}|D(\phi_n-u)|^2 \, \de\mm \\
    &= \limsup_{n \to \infty} \left( 2\int_{\X} \left|D\phi_n\right|^2\de\mm -  \int_{\X}|D(\phi_n+u)|^2 \, \de\mm \right) + 2\int_{\X}|Du|^2 \, \de\mm \\
    & \le \lim_{n \to \infty}2\int_{\X} \left|D\phi_n\right|^2\de\mm + 2\int_{\X}|Du|^2 \, \de\mm - \liminf_{n \to \infty} \int_{\X}|D(\phi_n+u)|^2 \, \de\mm  \\
    &=4\int_{\X}|Du|^2 \, \de\mm-4\liminf_{n \to \infty} \int_{\X}\left|D\!\left(\frac{\phi_n+u}{2}\right)\right|^2 \de\mm\le 0,
\end{align*}
where in the last passage we have used the convergence of $\left( (\phi_n+u)/2 \right)$ to $u$ in $L^2_{\loc}(\X)$ together with the lower semicontinuity of the Cheeger energy in $L^2_{\loc}(\X)$, i.e., Lemma \ref{low-cheeg}. Note that the above equivalence actually holds for any sequence in $ S^2(\X) \cap L^2_{\loc}(\X) $, not necessarily in $ \Lip_{bs}(\X) $.
\end{remark}

In the following, we let $H^1_{bs}\Xdm \equiv H^1_{bs}(\X)$ be the subspace of functions in $H^1(\X)$ (and therefore in $ \dH $) that in addition have a \emph{bounded support}. The next lemma, which will be crucial to our purposes, shows that these functions can be used to approximate any $ u \in \dH$ with a uniform pointwise bound.

\begin{lemma}\label{lem: approx-above}
 Let $\Xdm$ be an infinitesimally Hilbertian metric measure space that satisfies a local-to-global Poincar\'e inequality. Let $ u \in \dH $. Then there exists a sequence $ ( u_k ) \subset H^1_{bs}(\X) \cap L^\infty(\X) $ such that
 \begin{equation}\label{approx-conv}
  - u^- \le u_k \le u^+ \quad \forall k \in \N \qquad \text{and} \qquad
     \lim_{k \to \infty} \left\| u_k - u \right\|_{\dot{H}^1} = 0 .
 \end{equation}
 Moreover, for every $ v \in H^1_{bs}(\X)$ there exists $(\eta_n)\subset\Lip_{bs}(\X)$, with uniformly bounded support, converging to $v$ in $H^1(\X)$.
\end{lemma}
\begin{proof}
As a consequence of Remark \ref{rem: different definitions Sob}, we recall that the request $ |D(\phi_n-u)| \to 0 $ in $ L^2(\X) $ is equivalent to $ \left| D\phi_n \right| \to |Du|$ in $L^2(\X)$, a fact that we will repeatedly use in the sequel. From the definition of $ \dH $, we know that it is possible to pick a sequence $ ( \varphi_k ) \subset \Lip_{bs}(\X) $ such that
    \begin{equation}\label{e-phi}
\lim_{k \to \infty} \left\| \left|D\varphi_k \right|- |D  u| \right\|_{L^2(\X)} = \lim_{k \to \infty} \left\| \varphi_k - u \right\|_{L^2(B_r(x_0))} = 0
    \end{equation}
    for every $ x_0 \in \X$ and $r>0$.
    For each $ k \in \N$, let us set
    $$ u_k \coloneqq \varphi_k^+ \wedge u^+ - \varphi_k^- \wedge u^- . $$
    Recalling the identities
    $$
    \phi^+=\frac{|\phi|+\phi}{2},\qquad \phi^{-}=\frac{|\phi|-\phi}{2}, \qquad \phi\wedge\psi=\frac{\phi+\psi-|\phi-\psi|}{2},
    $$
    it is immediate to see that $ u_k \in H^1_{bs}(\X)$ as a consequence of the vector structure of $ \dH $ together with the chain-rule property of the minimal weak upper gradient, whereas $ u_k \in L^\infty(\X) $ because each $ \phi_k \in L^\infty(\X) $. Since
$$
\left| u_k - u \right| \le \left| \varphi_k - u \right| ,
$$
we readily deduce that $ u_k \to u $ in $ L^2(B_r(x_0))$ as $  k \to \infty $. In order to show the convergence of minimal weak upper gradients, we take advantage of the following inequalities:
    $$
    \begin{aligned}
& \, \int_{\X} \left| \left|D u_k\right| - |D u| \right|^2 \de\mm   \\
 = & \, \int_{\{ u>0 \}} \left| \left|D u_k\right| - |D u| \right|^2 \de\mm + \int_{\{ u< 0 \}} \left| \left|D u_k\right| - |D u|\right|^2 \de\mm \\
 = & \, \int_{\left\{ \varphi_k^+ < u  \right\} \cap \{ u>0 \} } \left| \left|D \varphi^+_k\right| - |D u| \right|^2 \de\mm + \int_{\left\{ \varphi_k^- < u^-  \right\} \cap \{ u< 0 \} } \left|  \left|D\varphi^-_k\right| - |D u| \right|^2 \de\mm \\
  \le & \, \int_{\left\{ \varphi_k < 0  \right\} \cap \{ u>0 \} } |Du|^2 \,\de\mm + \int_{\left\{ \varphi_k > 0  \right\} \cap \{ u< 0 \} } |D u|^2 \, \de\mm + \int_{\X} \left| |D \varphi_k| - |D u| \right|^2 \de\mm ,
  \end{aligned}
     $$
  where we have used the locality property of the minimal weak upper gradient.   
     The rightmost integral in the last line clearly vanishes as $ k \to \infty $ due to \eqref{e-phi}; moreover, since up to subsequences $ ( \varphi_k ) $ converges pointwise $\mm$-a.e.\ to $ u$ and $ |D u|^2 \in L^1(\X)  $, by dominated convergence we have
     $$
\lim_{k \to \infty} \left( \int_{\left\{ \varphi_k < 0  \right\} \cap \{ u>0 \} } \left| D u \right|^2 \de\mm + \int_{\left\{ \varphi_k > 0  \right\} \cap \{ u<0 \} } \left|  D u \right|^2 \de\mm \right)  =0 ,
     $$
which completes the proof of the first part of the statement.

Now, let $v\in H^1_{bs}(\X)$ and set $ \mathsf{C} \coloneqq \supp(v)$. By definition, we have $v\in L^2(\X)$ and $ v \in S^2(\X)$. From the above-recalled density of $\Lip_{bs}(\X)$ in $H^1(\X)$, there exists a sequence $(\phi_n)\subset \Lip_{bs}(\X)$ such that $(\phi_n)$ converges to $v$ in the $H^1(\X)$ norm. Let 
$$
\psi(x) \coloneqq \max\!\left\{1-\di(\mathsf{C},x),0 \right \} \in \Lip_{bs}(\X) .
$$
We claim that $(\eta_n)\coloneqq(\psi\phi_n)$ is a sequence of $\Lip_{bs}(\X)$ functions converging to $v$ in $L^2(\X)$ and satisfying $\left|D\eta_n\right| \to |Dv|$ in $L^2(\X)$. Indeed, $(\eta_n)\subset \Lip_{bs}(\X)$ as products of $\Lip_{bs}(\X)$ functions, and we have 
$$
\int_{\X}|\eta_n-v|^2\,\de\mm=\int_{ \mathsf C}|\phi_n-v|^2\,\de\mm+\int_{\mathsf{C}^c}|\psi\phi_n|^2\, \de\mm\le \int_{\mathsf C}|\phi_n-v|^2\,\de\mm+\int_{\mathsf {C}^c}\phi_n^2\,\de\mm \to 0
$$
as $n\to \infty$, since $\phi_n\to v$ in $L^2(\X)$ and $  \psi(\X) \subset [0,1]$.
Moreover, the locality of the minimal weak upper gradient yields $\left|D\eta_n\right|=\left|D\phi_n\right|$ $\mm$-a.e.\ on $\mathsf C$ and $|Dv|=0$ $\mm$-a.e.\ on $\X \setminus \mathsf C$, so that (also using the algebra structure of $ S^2(\X) \cap L^\infty(\X) $)
\begin{equation*}\label{cutoff}
\begin{aligned}
& \int_{\X} \left|\left|D\eta_n\right|-|Dv|\right|^2\de\mm \\
= & \int_{\mathsf C}\left| \left|D\phi_n \right|-|Dv|\right|^2 \de\mm+\int_{\X\setminus \mathsf C}\left|D\eta_n\right|^2\de\mm\\
\le &\int_{\mathsf C} \left|\left|D\phi_n\right|-|Dv|\right|^2\de\mm + \int_{\X\setminus \mathsf C}\left(|D\phi_n|^2 \, \psi^2+\phi_n^2 \, |D\psi|^2 + 2\psi|\phi_n||D\phi_n||D\psi|\right)\de\mm\\
\le &\int_{\mathsf C}\left|\left|D\phi_n\right|-|Dv|\right|^2\de\mm+2\int_{\X\setminus \mathsf C}\left(|D\phi_n|^2+\phi_n^2\right)\de\mm\to 0
\end{aligned}
\end{equation*}
as $n\to \infty$, since $\phi_n\to v$ and $\left|D\phi_n \right|\to |Dv|$ in $L^2(\X)$, and $|D\psi|\le \lip_a(\psi)\le 1$. This shows that $\left|D\eta_n \right|\to |Dv|$ in $L^2(\X)$, concluding the proof.
\end{proof}

Next, let us denote by $H^{-1}\Xdm \equiv H^{-1}(\X)$ the \emph{dual space} of $\big(\dH,\|\cdot\|_{\dot{H}^1} \big)$, and by ${}_{H^{-1}}\langle \cdot,\cdot\rangle_{\dot{H}^1} :\duH\times\dH\to\R$ the corresponding duality pairing. Under the infinitesimal Hilbertian property, we can introduce the canonical Riesz isomorphism from $\dH$ onto $\duH$ by 
\begin{equation*}
    -\mathbf{\Delta}:\dH\to\duH, \qquad (-\mathbf{\Delta}u)(v)\coloneqq \int_{\X}\nabla u\cdot \nabla v\,\de\mm \quad \forall u,v\in \dH,
\end{equation*}
so that 
$$
\langle f,g\rangle\coloneqq {}_{H^{-1^{\phantom{A^a}}}}\!\!\!\!\!\!\!\!\left\langle f,(-\mathbf{\Delta})^{-1}(g)\right\rangle_{\dot{H}^1} \qquad \forall f,g\in\duH
$$
provides the canonical scalar product that makes $H^{-1}(\X)$ a Hilbert space too. The notation $ \mathbf{\Delta} $ is justified via the following routine identification. Whenever we write $f\in \duH\cap L^1_{\loc}(\X)$ we mean that $f\in  L^1_{\loc}(\X)$ and that it can be uniquely extended to a functional on $\duH$, which we keep denoting by $ f $, satisfying
$$
{}_{H^{-1^{\phantom{A}}}}\!\!\!\!\langle f,\phi\rangle_{\dot{H}^1}\coloneqq{}\int_{\X}f\varphi\,\de\mm  \qquad \forall \phi\in\Lip_{bs}(\X).$$
Hence, if this is the case for the functional $ -\mathbf{\Delta} u $ defined above, it means that
$$
\int_{\X}\nabla u\cdot \nabla \phi \,\de\mm =  \int_{\X}f\varphi\,\de\mm \qquad \forall \phi\in\Lip_{bs}(\X),
$$
that is, $ -\mathbf{\Delta}u $ can be identified \emph{pointwise} by the function $f$. Recalling the density of $ \Lip_{bs}(\X) $ in $ \dot{H}^1(\X) $, we observe that $ f \in L^1_{\loc}(\X) $ can be (uniquely) extended to a functional in $ H^{-1}(\X) $ if and only if there exists a constant $C>0$ such that 
$$\int_{\X}f\varphi\,\de\mm\le C \, \|\phi\|_{\dot{H}^1}\qquad \forall\phi\in\Lip_{bs}(\X).$$
In this situation, through a standard truncation procedure (applied to the sequence $(\eta_n)$ provided by Lemma \ref{lem: approx-above}), we can also deduce the identity
\begin{equation}\label{exended-id}
{}_{H^{-1^{\phantom{A}}}}\!\!\!\!\langle f,v\rangle_{\dot{H}^1}=\int_{\X} f v \, \de\mm \qquad \forall v \in {H}^1_{bs}(\X) \cap L^\infty(\X) .
\end{equation}

\begin{lemma}\label{dens-L1loc}
Let $\Xdm$ be an infinitesimally Hilbertian metric measure space that satisfies a local-to-global Poincar\'e inequality. Then $\duH \cap L^1_{\loc}(\X)$ is dense in $\duH$.
\end{lemma}
\begin{proof}
 We rely on a classical result in functional analysis: if $Y$ is a reflexive Banach space that is continuously and densely embedded into another Banach space $Z$, then the dual space $Z'$ is continuously and densely embedded into $Y'$. 
    
In our setting, we choose $Y = \dH$ and $Z = L^2(\X, \mu)$, where $\mu$ is precisely the measure provided by Proposition \ref{lem: from ltgP to L2mu}. We are in a position to apply the above abstract  result since $\dH$ is a Hilbert space thanks to Proposition \ref{prop: dH Hilbert}, and therefore it is reflexive. Again by Proposition \ref{lem: from ltgP to L2mu}, for every $u \in \dH$ we have
        $$
        \|u\|_{L^2(\X, \mu)}^2 = \int_{\X} u^2 \, \de\mu \le \int_{\X} |Du|^2 \, \de\mm = \|u\|_{\dot{H}^1}^2,
        $$
        hence $\dH$ is continuously embedded into $L^2(\X, \mu)$. Finally, this inclusion is also dense because we know that $\Lip_{bs}(\X)$ is contained in $\dH$ and by Lemma \ref{lem: Lip dense L2} we also know that $\Lip_{bs}(\X)$ is dense in $L^2(\X, \mu)$. 
        
    As a result, we can assert that $\left(L^2(\X, \mu)\right)'$ is continuously and densely embedded into the dual space $\duH$. By the Riesz representation theorem, the dual of $L^2(\X, \mu)$ can be canonically identified with $L^2(\X, \mu)$ itself, and therefore $L^2(\X, \mu)$ acts on $\dH$ as a dense subspace of $\duH$ via the duality pairing
    $$
    \langle g, u \rangle \coloneqq \int_{\X} g u\, \de\mu, \qquad \forall g \in L^2(\X, \mu), \; \forall u \in \dH.
    $$
    Using the notation of Proposition \ref{lem: from ltgP to L2mu}, we know that $\mu=\rho\mm$ and for any bounded Borel set $B \subset \X$, there exist constants $0 < c_1 \le c_2$ such that $c_1 \le \rho \le c_2$ holds $\mm$-a.e.\ on $B$.
    Now, we may rewrite the action of any $g \in L^2(\X, \mu)$ in terms of the reference measure $\mm$:
    $$
    \int_{\X} g u \,\de\mu = \int_{\X} (g \rho) u \,\de\mm.
    $$
    Let $\tilde{g} \coloneqq g \rho$. Clearly, we have $\tilde{g} \in L^1_{\loc}(\X)$, since for any bounded Borel set $B \subset \X$ it holds
    $$
    \int_{B} |\tilde{g}|\, \de\mm = \int_{B} |g| \rho\, \de\mm = \int_{B} |g|\, \de\mu \le \mu(B)^{\frac 1 2} \,  \|g\|_{L^2(B, \mu)} < +\infty,
    $$
    where $\mu(B) < +\infty$ because $\mm(B) < +\infty$ and $\mu \le c_2 \mm$ on $B$. 
    
    In conclusion, every functional in the dense subspace $\left(L^2(\X, \mu)\right)' \subset \duH$ can be represented as the integration against a function $\tilde{g} \in L^1_{\loc}(\X)$. This implies, in particular, that $\left(L^2(\X, \mu)\right)' \subset \duH \cap L^1_{\loc}(\X)$, and since $\left(L^2(\X, \mu)\right)'$ is dense in $\duH$, the space $\duH \cap L^1_{\loc}(\X)$ must also be dense in $\duH$, which ends the proof.
\end{proof}

\section{Nonlinear diffusions as Hilbertian gradient flows}\label{sec:GF}

 In the sequel, we assume once and for all that $\Xdm$ satisfies a local-to-global Poincar\'e inequality and that it is infinitesimally Hilbertian, in the sense of Definitions \ref{def: locglobPoin} and \ref{def: infHilb}, respectively. The goal is to reproduce, in this setting, a gradient flow on $ H^{-1}(\X) $ in the spirit of \cite{Bre}.

\subsection{Driving energy functional}
Let $j:\R\to [0,+\infty)$ be a $C^1(\R)$, strictly convex, and superlinear function, i.e., satisfying 
\begin{equation*}\label{eq:suplin}
\lim_{|r|\to+\infty}\frac{j(r)}{|r|} = +\infty .
\end{equation*}
We also make the additional assumptions $j(0)=j'(0)=0$. Then, let us define the functional
\begin{equation}\label{funct-J}
\mathcal{J}:\duH\to [0,+\infty],\qquad \mathcal{J}(u)\coloneqq \begin{cases} \int_{\X}j(u) \, \de\mm & \text{ if } u \in H^{-1}(\X) \cap L_{\loc}^{1}(\X) \text{ and } j(u) \in L^{1}(\X), \\ +\infty & \text{ otherwise,} \end{cases} 
\end{equation}
with domain 
$$
\mathcal{D}(\mathcal{J}) \coloneqq \left\{ u\in \duH :\; u\in \duH\cap L^1_{\loc}(\X), \;  j(u)\in L^1(\X) \right\} .
$$
We now prove two key properties of the functional $ \mathcal{J} $.

\begin{lemma}\label{lem: domJ convex and dense}
  The domain $\mathcal{D}(\mathcal{J})$ is a convex and dense subset of $\duH$. In particular, $\mathcal{J}$ is a proper convex functional. 
\end{lemma}
\begin{proof}
The convexity of $\mathcal{D}(\mathcal{J})$ and $\mathcal{J}$ is an immediate consequence of the convexity of $j$ and the fact that $ H^{-1}(\X) $ is a vector space. We conclude the proof by showing that the image of $\Lip_{bs}(\X)$ under the continuous embedding into $H^{-1}(\X)$, via a weighted $L^2$ space,  is contained in $\mathcal{D}(\mathcal{J})$ and is dense w.r.t.\ the strong $H^{-1}(\X)$ topology.

Along the proof of Lemma \ref{dens-L1loc}, we have already observed that $ L^2(\X, \mu) \equiv \left( L^2(\X, \mu) \right)' $ is continuously and densely embedded into $ H^{-1}(\X) $, where $ \mu = \rho \mm $ is the same measure as in Proposition \ref{lem: from ltgP to L2mu}. On the other hand, Lemma \ref{lem: Lip dense L2} ensures that $ \Lip_{bs}(\X) $ is in turn dense in $ L^2(\X, \mu) $. Hence, we are only left with proving that the space of functions of the form $ \tilde{\phi} = \phi \rho  $, for $ \phi \in \Lip_{bs}(\X)  $, is contained in $ \mathcal{D}(\mathcal{J}) $. However, this is readily seen because
$$
   \mathcal{J}(\tilde{\phi}) = \int_{\X} j(\tilde{\phi}) \, \de\mm = \int_{B} j(\tilde{\phi}) \, \de\mm = \int_{B} j(\phi \rho) \, \de\mm \le \max\!\left\{ j(Mc_2) , j(-M c_2) \right\} \mm(B) < +\infty ,
$$
where $ M $ is the $ L^\infty(\X) $ norm of $\phi$, $B$ is its support, and $ c_2 $ is the bound from above for $\rho$ in $B$. Note that, outside of $B$, we have crucially exploited the property $j(0)=0$.
\end{proof}

\begin{lemma}\label{prop: Jconvlsc}
 The functional $ \mathcal{J} $ is lower semicontinuous on $H^{-1}(\X)$.   
\end{lemma} 
\begin{proof}
Without loss of generality, we can consider a sequence $(u_{n}) \subset H^{-1}(\X) \cap L_{\loc}^{1}(\X)$ such that  $u_{n} \to u$ in $H^{-1}(\X)$ and $ \lambda \coloneqq \sup_{n \in \N} \int_{\X}j(u_{n}) \, \de\mm < + \infty$. First of all, let us prove that $u_{n} \rightharpoonup u$ weakly in $L^{1}_{\loc}(\X)$ by using the Dunford-Pettis theorem. To this end, let $B\subset \X$ be any bounded Borel set; by virtue of the superlinearity of $j$, for every $ a>0 $ there exists $ R>0 $ such that $ {j(r)}/{|r|} \ge a $ for all $|r| \ge R$. Therefore, 
\begin{align*} \int_{B}|u_{n}| \, \de\mm = & \int_{\left\{x \in B : \ |u_{n}(x)| \ge R \right\}}|u_{n}| \, \de\mm + \int_{\left\{x \in B : \ |u_{n}(x)| < R \right\}}|u_{n}| \, \de\mm \\
\le & \int_{B}\frac{j(u_{n})}{a} \, \de\mm + R \, \mm(B) \le \frac{\lambda}{a} + R \, \mm(B) ,
\end{align*}
which, given the arbitrariness of $a$ and $B$, shows simultaneously that $(u_n)$ is bounded and uniformly integrable in $L^1_{\loc}(\X)$. Hence, the Dunford-Pettis theorem is applicable, ensuring the existence of a subsequence $\left(u_{n_{k}}\right)$ converging weakly in $ L^1_{\loc}(\X) $ to some $\tilde{u} \in L^{1}_{\loc}(\X)$. On the other hand, we already know that $u_{n} \to u$ in $H^{-1}(\X)$, thus we may  conclude that $ \widetilde {u} = u $ (using, e.g., the above density properties of $ \Lip_{bs}(\X) $) and $u_{n} \rightharpoonup u$ weakly in $L^{1}_{\loc}(\X)$.

Next, we note that for every $ r>0 $ and any fixed $x_0 \in \X$ the functional (let $ B_r \equiv B_r(x_0) $)
$$ 
u \mapsto \int_{B_r} j(u) \, \de\mm  \qquad \forall u \in L^1(B_r)
$$ 
is convex and lower semicontinuous in $ L^1(B_r) $ by Fatou's lemma. In particular, owing to Mazur's lemma, it is also weakly lower semicontinuous in $ L^1(B_r) $. Hence, exploiting this property for the sequence $ (u_n) $, we find
$$
\int_{B_r} j(u) \, \de\mm \le \liminf_{n \to \infty}  \int_{B_r} j(u_n) \, \de\mm \le \liminf_{n \to \infty}  \int_{\X} j(u_n) \, \de\mm .
$$
Letting $r \to +\infty$ finally yields the thesis.
\end{proof}

\subsection{Characterization of the subdifferential}
We now define the operator $ \mathcal{A} $ on $\duH$, with domain 
\begin{equation}\label{domA}
\mathcal{D}(\mathcal{A})\coloneqq \left\{u\in \duH\cap L_{\loc}^1(\X): \; j'(u)\in \dH \right\} ,
\end{equation}
as
\begin{equation}\label{opA}
\mathcal{A} u = - \mathbf{\Delta}\!\left(j'(u)\right) \qquad \forall u \in \mathcal{D}(\mathcal{A}) .
\end{equation}
Upon denoting by $\partial \mathcal{J}$ the subdifferential of the convex functional $\mathcal{J}$, we start by proving that $ \mathcal{A} \subset \partial\mathcal{J}$ taking advantage of the following key result, which is the counterpart of \cite{Bre}*{Lemma 2}. 

\begin{lemma}\label{lem: h int}
Let $F \in H^{-1}(\X) \cap L^{1}_{\loc}(\X)$ and  $w \in \dH$. Let $g \in L^{1}(\X)$ and $ h \in L^0(\X)$ be such that  
\begin{equation}\label{eq: dis btw functions}
g \le h \le Fw \qquad \mm\text{-a.e.}
\end{equation}
Then $h \in L^{1}(\X)$ and 
$$
\int_{\X}h\, \de\mm\le
{}_{H^{-1^{\phantom{A}}}}\!\!\!\!\langle F,w\rangle_{\dot{H}^1} .
$$
\end{lemma}
\begin{proof}
Thanks to Lemma \ref{lem: approx-above}, there exists a sequence $(w_k) \subset {H}^1_{bs}(\X) \cap L^\infty(\X)$ such that
\begin{equation*}\label{eq: bound_wn}
        - w^- \le w_k \le w^+ \quad \forall k \in \N \qquad \text{and} \qquad \lim_{k \to \infty} \| w_k - w \|_{ \dot{H}^1 } = 0.
\end{equation*}
Since $w_k \to w$ in $\dH$ (which implies $L^2_{\loc}(\X)$ convergence) as $ k \to \infty $, we can extract a subsequence, which we do not relabel, such that $w_k \to w$ pointwise $\mm$-a.e.\ on $\X$. We now define the functions $r_k \in L^0(\X)$ as
\begin{equation*}
r_k \coloneqq 
\begin{cases} 
            \frac{w_k}{w} & \text{where } w \neq 0, \\ 
            0 &  \text{where } w = 0.
\end{cases}
\end{equation*}
Note that $0 \le r_k \le 1$ by construction. Because $w_k \to w$ $\mm$-a.e., it follows immediately that $r_k \to \chi_{\{w \neq 0\}}$ $\mm$-a.e.\ as $k \to \infty$.

Next, let us set $h_k \coloneqq h r_k$ and $g_k \coloneqq g r_k$. We can multiply \eqref{eq: dis btw functions} by $r_k$ to preserve the pointwise inequalities obtaining
\begin{equation*}
     g_k \le h_k \le F w_k  \qquad \mm\text{-a.e.\ on } \X ,
\end{equation*}
observing that on $ \{ w = 0 \} $ all of these three functions vanish. Hence, rearranging terms gives $0 \le h_k - g_k \le F w_k - g_k$. Because $F \in H^{-1}(\X) \cap L^1_{\loc}(\X)$ and $w_k \in {H}^1_{bs}(\X) \cap L^\infty(\X) $, the action of $F$ on $w_k$ is given by pure integration (recall \eqref{exended-id}). As a result, integrating over $\X$ yields
\begin{equation}\label{eq: int_bound}
        \int_{\X} (h_k - g_k)\, \de\mm \le \int_{\X} F w_k\, \de\mm - \int_{\X} g_k\, \de\mm = {}_{H^{-1^{\phantom{A}}}}\!\!\!\!\langle F,w_k\rangle_{\dot{H}^1} - \int_{\X} g_k\, \de\mm.
\end{equation}
We now need to pass to the limit as $ k \to \infty$. As for the left-hand side of \eqref{eq: int_bound}, since $h_k - g_k \ge 0$ and $h_k - g_k \to (h - g) \chi_{\{w \neq 0\}}$ $\mm$-a.e.\ as $k \to \infty$, from Fatou's Lemma we can infer that
\begin{equation*}
        \int_{\{w \neq 0\}} (h - g)\, \de\mm \le \liminf_{k \to \infty} \int_{\X} (h_k - g_k)\, \de\mm.
\end{equation*}
Regarding the right-hand side of \eqref{eq: int_bound}, by strong $ \dot{H}^1(\X) $ convergence in the dual pairing we have 
$$
{}_{H^{-1^{\phantom{A}}}}\!\!\!\!\langle F,w_k\rangle_{\dot{H}^1} \underset{k \to \infty}{ \longrightarrow } {}_{H^{-1^{\phantom{A}}}}\!\!\!\!\langle F,w\rangle_{\dot{H}^1} .
$$
Moreover, since $|g_k| \le |g|$ and $g \in L^1(\X)$, by dominated convergence it follows that $\int_{\X} g_k \, \de\mm \to \int_{\{w \neq 0\}} g \, \de\mm$ as $k \to \infty$. Combining these limits gives
\begin{equation*}
        \int_{\{w \neq 0\}} (h - g) \, \de\mm \le {}_{H^{-1^{\phantom{A}}}}\!\!\!\!\langle F,w\rangle_{\dot{H}^1} - \int_{\{w \neq 0\}} g\, \de\mm.
\end{equation*}
Recalling that $g \in L^1(\X)$ and $ h-g \ge 0 $ $\mm$-a.e., this upper bound  implies that $h$ is integrable on the set $\{w \neq 0\}$ and
\begin{equation}\label{eq: bound_w_neq_0}
        \int_{\{w \neq 0\}} h \,\de\mm \le {}_{H^{-1^{\phantom{A}}}}\!\!\!\!\langle F,w\rangle_{\dot{H}^1}.
\end{equation}
Finally, let us deal with the set $\{w = 0\}$. Clearly, inequality \eqref{eq: dis btw functions} reduces to
\begin{equation*}
        g \le h \le 0 \qquad \mm\text{-a.e.\ on } \{w = 0\}.
\end{equation*}
Since $g \in L^1(\X)$, it follows that $h$ is also integrable on $\{w = 0\}$ and $\int_{\{w = 0\}} h \,\de\mm \le 0$. Therefore, $h \in L^1(\X)$. In particular, adding the integral over $\{w = 0\}$ to \eqref{eq: bound_w_neq_0} preserves the inequality:
\begin{equation*}
        \int_{\X} h\, \de\mm = \int_{\{w \neq 0\}} h\, \de\mm + \int_{\{w = 0\}} h\, \de\mm \le  {}_{H^{-1^{\phantom{A}}}}\!\!\!\!\langle F,w\rangle_{\dot{H}^1} + 0 =  {}_{H^{-1^{\phantom{A}}}}\!\!\!\!\langle F,w\rangle_{\dot{H}^1} ,
\end{equation*}
which gives the desired result and concludes the proof.
\end{proof}

\begin{proposition}[Monotonicity]\label{prop: A sub part J}
We have $ \mathcal A \subset \partial \mathcal{J}$. In particular, $ \mathcal A $ is a monotone operator.
\end{proposition}
\begin{proof}
Let $u\in \mathcal{D}(\mathcal{A})$ and $f=\mathcal{A}u$, i.e., $u \in H^{-1}(\X) \cap L_{\loc}^{1}(\X)$ and $f = -\mathbf{\Delta} w$ with $w\coloneqq j'(u)\in\dH$. Let $v \in \mathcal{D}(\mathcal{J})$. Since $ j $ is a $C^1(\R)$ convex function, we have $j(v) - j(u) \ge w(v - u)$ $\mm$-a.e.\ on $\X$. Applying Lemma \ref{lem: h int} with $F = u - v$, $h = j(u) - j(v)$, and $g =- j(v)$  (recall that $j$ is non-negative), we conclude that $j(u) \in L^{1}(\X)$ and 
$$
\int_{\X}j(v) \, \de\mm - \int_{\X}j(u) \, \de\mm \ge  {}_{H^{-1^{\phantom{A}}}}\!\!\!\!\langle v-u,w\rangle_{\dot{H}^1} =  {}_{H^{-1^{\phantom{A^a}}}}\!\!\!\!\!\!\!\!\left\langle v-u, (-\mathbf{\Delta})^{-1}(f)  \right\rangle_{\dot{H}^1} = \langle v - u , f \rangle ,
$$
whence $ u \in \mathcal{D}\!\left(\partial \mathcal{J}\right) $ and $f \in \partial\mathcal{J}(u)$, which entails $ \mathcal{A} \subset \partial \mathcal{J} $ given the arbitrariness of $u$. The monotonicity of $ \mathcal{A} $ then follows from the monotonicity of $ \partial\mathcal{J} $.
\end{proof}

Our next goal is to prove that $ \mathcal{A} $ is \emph{maximal} monotone. To this aim, for every $f\in \duH$ we introduce the functional $\mathcal{I}_f:\dH\to (-\infty,+\infty]$ defined as 
\begin{equation*}\label{def: Energy I}
\mathcal{I}_f(w)\coloneqq\begin{cases}
    \int_{\X}\Gamma(w)\,\de\mm+\frac{1}{2}\int_{\X}|D w|^{2} \, \de\mm - {}_{H^{-1^{\phantom{A}}}}\!\!\!\!\langle f,w\rangle_{\dot{H}^1}  & \textrm{ if } w\in \dH \textrm{ and } \Gamma(w)\in L^1(\X),\\
    +\infty &\textrm{ otherwise},
\end{cases}
\end{equation*}
where 
$$
\Gamma(w)\coloneqq\int_{0}^{w}\gamma(v) \, \de v
$$
and $\gamma: \R\to\R$ is the inverse function of $j'$. As usual, we set 
$$
\mathcal{D}\!\left(\mathcal{I}_f\right)
\coloneqq \big\{w\in \dH : \; \Gamma(w)\in L^1(\X) \big\}
$$
to be the (finiteness) domain of $\mathcal{I}_f$. By the properties of the function $j$, it is immediate to see that $\gamma$ is well-defined, continuous, strictly increasing, with
$$
\gamma(0)=0 \qquad \text{and} \qquad \lim_{w \to \pm\infty} \gamma(w)=\pm\infty .
$$
In particular, $\gamma$ is surjective and $\Gamma$ is a convex and superlinear function such that $\Gamma(w)\ge 0$ for every $w\in \R$ and $\Gamma(0)=0$.

We now show that $\mathcal{I}_f$ is proper and bounded below, along with some further basic properties.
\begin{lemma}
For every $f\in \duH$, the following hold:
\begin{enumerate}
    \item $\mathcal{D}(\mathcal{I}_f)$ is convex with $\Lip_{bs}(\X)\subset \mathcal{D}\!\left(\mathcal{I}_f\right)$; 
    \smallskip
    \item $\inf\!\big\{\mathcal{I}_f(w) :\; w\in \dH \big\} \in \R $; 
    \smallskip 
    \item $\mathcal{I}_f$ is convex and lower semicontinuous on $\dH$. In particular, there exists 
    $$
    w_0 \coloneqq \argmin \big\{\mathcal{I}_f(w)  :\; w \in \dH \big\} .
    $$
\end{enumerate}
\end{lemma}
\begin{proof}
Let us deal with each point separately.

\smallskip
\noindent (i) The convexity of $\mathcal{D}\!\left(\mathcal{I}_f\right)$ is an immediate consequence of the convexity of $\Gamma$ and the vector structure of $\dH$ and $L^1(\X)$. Since $ \Lip_{bs}(\X) \subset \dot{H}^1(\X) $, it is plain that for every $ \phi \in \Lip_{bs}(\X) $ the last two terms in the definition of $ \mathcal{I}_f(\phi) $ are finite. Moreover, in view of $ \Gamma(0)=0 $ and the fact that the support of $ \varphi $ is bounded, it is apparent that also the first integral is finite:
$$
\int_{\X} \Gamma(\phi) \, \de \mm \le \max\left\{ \Gamma\!\left(\| \phi \|_{L^\infty(\X)}\right), \Gamma\!\left(-\| \phi \|_{L^\infty(\X)}\right) \right\} \mm(\supp(\phi)) <+\infty . 
$$
Hence, $ \Lip_{bs}(\X) \subset \mathcal{D}\!\left(\mathcal{I}_f\right) $.

\smallskip
\noindent (ii) It can be shown using $\Gamma(w)\ge 0$ and the following lower estimate:
\begin{equation}\label{lower-est}
\mathcal{I}_f(w)\ge \frac{1}{2}\int_{\X}|D w|^{2} \,\de\mm - {}_{H^{-1^{\phantom{A}}}}\!\!\!\!\langle f,w\rangle_{\dot{H}^1} \ge \frac{1}{2} \left\|w\right\|^2_{\dot{H}^1}-\left\|f\right\|_{H^{-1}}\|w\|_{\dot{H}^1}\ge -\frac{1}{2}\left\|f\right\|^2_{H^{-1}} \quad \forall w \in \dH .
\end{equation}

\smallskip 
\noindent (iii) Owing to the convexity of the maps $w\mapsto \Gamma(w)$ and $w\mapsto |Dw|^2$ (consequence of the infinitesimal Hilbertianity), and to the linearity of the last term, it is plain to see that $w\mapsto \mathcal{I}_f(w)$ is also convex. Moreover, it is clear that $w\mapsto \|w\|_{\dot{H}^1}$ and $w\mapsto {}_{H^{-1^{\phantom{A}}}}\!\!\!\!\langle f, w \rangle_{\dot{H}^1}$ are strongly continuous in $\dH$. On the other hand,  $w\mapsto\int_{\X}\Gamma(w) \, \de\mm$ is strongly lower semicontinuous as a consequence of Fatou's lemma (recall that convergence in $ \dH $ implies pointwise convergence $\mm$-a.e.\ up to subsequences), concluding the proof that the functional $\mathcal{I}_f$ is convex and strongly lower semicontinuous on $\dH$. Hence, by Mazur's lemma, it is also weakly lower semicontinuous, and estimate \eqref{lower-est} shows that it is in addition coercive. Because $ \dH $ is Hilbert, a standard application of the direct method in the calculus of variations guarantees that $ \inf \mathcal{I}_f $ is achieved by some $w_0 \in \dH$.
\end{proof}

\begin{proposition}[Maximality]\label{prop: A=partJ}
For every $f\in \duH$ there exists a unique $w_0 \in \dH$, with $ \gamma(w_0) \in H^{-1}(\X) \cap L^1_{\loc}(\X) $, such that $(-\mathbf{\Delta})w_0+\gamma(w_0)=f$, which can be characterized as the minimum point of the functional $ \mathcal{I}_f$. In particular, the operator $ \mathcal{A} $ is maximal monotone and $ \mathcal{A} = \partial \mathcal{J} $. 
\end{proposition}
\begin{proof}
Thanks to the previous lemma, we know that there exists $w_0\in\dH$, with $\Gamma(w_0)\in L^1(\X)$, such that
$$\mathcal{I}_f(w_0)\le \mathcal{I}_f(w) \qquad \forall w\in\dH.$$
Our main goal is to prove that $ w_0 $ solves $(-\mathbf{\Delta})w_0+\gamma(w_0)=f$. 

Given an arbitrary (but fixed) $w \in  \Lip_{bs}(\X) $, let us consider the map
$$
t \mapsto \mathcal{I}_f((1-t)w_{0}+tw) , \quad t\in [0,1],
$$
which is a real convex function with minimum at $t=0$, so that $\mathcal{I}_f(w_0)\le \mathcal{I}_f(w_0+t(w-w_0))$ for all $t\in [0,1]$. Using the definition of $\mathcal{I}_f$ and the (Hilbertian) properties of $ |D(\cdot)| $, we have:
\begin{align*}
    &\int_{\X}\Gamma(w_0)\,\de\mm+\frac{1}{2}\int_{\X}|D w_0|^{2} \, \de\mm-{}_{H^{-1^{\phantom{A}}}}\!\!\!\!\langle f,w_0\rangle_{\dot{H}^1} \\
    \le & \int_{\X}\Gamma(w_{0}+t(w-w_{0})) \, \de\mm+\frac{1}{2}\int_{\X}|D w_{0}|^{2} \, \de\mm+\frac{1}{2} \, t^{2}\int_{\X}|D(w-w_{0})|^{2} \, \de\mm\\
    &+t\int_{\X}\nabla w_0\cdot \nabla(w-w_{0})\,\de\mm 
    -{}_{H^{-1^{\phantom{A}}}}\!\!\!\!\langle f,w_0\rangle_{\dot{H}^1} - t \, {}_{H^{-1^{\phantom{A}}}}\!\!\!\!\langle f,w-w_0\rangle_{\dot{H}^1} ,
\end{align*}
which implies
\begin{equation}\label{dis: int diff quot}
\begin{aligned}
& \int_{\X}\frac{\Gamma(w_{0})-\Gamma(w_{0}+t(w-w_{0}))}{t} \, \de\mm \\
\le &  \, \underbrace{\frac{1}{2} \, t \int_{\X}|D(w-w_{0})|^{2} \, \de\mm+\int_{\X}\nabla w_0\cdot \nabla(w-w_{0})\,\de\mm-{}_{H^{-1^{\phantom{A}}}}\!\!\!\!\langle f,w-w_0\rangle_{\dot{H}^1}}_{\eqqcolon C(t)}
\end{aligned}
\end{equation}
for every $t\in(0,1]$. Firstly, we observe that by the convexity of $\Gamma$ it holds
$$
\gamma(w_0)(w-w_0)\le \Gamma(w)-\Gamma(w_0) ,
$$
so that $[\gamma(w_0)(w-w_0)]^+\in L^1(\X)$. Moreover, still the convexity of $\Gamma$ entails
$$
\frac{\Gamma(w_{0})-\Gamma(w_{0}+t(w-w_{0}))}{t}\ge\Gamma(w_{0})-\Gamma(w)\in L^{1}(\X) \qquad \forall t\in(0,1] .
$$
Hence, by sending $t \to 0^+$ in \eqref{dis: int diff quot} (along sequences) we can thus infer that
\begin{equation}\label{eq: int neg part}
-\int_{\X}\gamma(w_0)(w-w_0) \, \de\mm\le \liminf_{t\rightarrow0^{+}}C(t)=\int_{\X}\nabla w_0\cdot \nabla(w-w_{0})\,\de\mm-{}_{H^{-1^{\phantom{A}}}}\!\!\!\!\langle f,w-w_0\rangle_{\dot{H}^1}
\end{equation}
as a consequence of Fatou's lemma, where we have used that
$$
\lim_{t\rightarrow0^{+}} \frac{\Gamma(w_{0})-\Gamma(w_{0}+t(w-w_{0}))}{t}=-\gamma(w_{0})(w-w_{0}).
$$
In particular, from inequality \eqref{eq: int neg part} it follows that also $[\gamma(w_0)(w-w_0)]^- \in L^1(\X)$, whence $\gamma(w_0)(w-w_0)\in L^1(\X)$. Next, we note that by replacing $w$ with $-w$ in the previous arguments we can deduce that $\gamma(w_{0})(-w-w_{0})\in L^{1}(\X)$, which therefore implies
\begin{equation*}\label{L1-loc}
\gamma(w_0)w_0\in L^1(\X) \qquad \textrm{and} \qquad \gamma(w_{0})w\in L^{1}(\X).
\end{equation*}
As a result, we have $ \gamma(w_0) \in L^1_{\loc}(\X) $, since for every bounded Borel set $ B $ it holds
$$
\begin{aligned}
\int_{B} \left| \gamma(w_0) \right| \de \mm = & \int_{\left\{x \in B: \;  | w_0 | \le 1 \right\}} \left| \gamma(w_0) \right| \de \mm  + \int_{\left\{x \in B: \; | w_0 |>1 \right\}} \left| \gamma(w_0) \right| \de \mm    \\
\le & \max\!\left\{ -\gamma(-1) , \gamma(1) \right\} \mm(B) + \int_{\left\{x \in B: \; | w_0 |>1 \right\}} \left| \gamma(w_0) w_0 \right| \de \mm \\
\le &  \max\!\left\{ -\gamma(-1) , \gamma(1) \right\} \mm(B) + \int_{B} \left| \gamma(w_0) w_0 \right| \de \mm < +\infty .
\end{aligned}
$$
We may then write \eqref{eq: int neg part} as 
$$
-\int_{\X}\gamma(w_0)w\,\de\mm+\int_{\X}\gamma(w_0)w_0\,\de\mm\le \int_{\X}\nabla w_0\cdot \nabla(w-w_{0})\,\de\mm-{}_{H^{-1^{\phantom{A}}}}\!\!\!\!\langle f,w-w_0\rangle_{\dot{H}^1} ,
$$ 
that is, rearranging terms, 
\begin{equation}\label{eq: ineq in w}
\int_{\X}|D w_{0}|^{2} \, \de\mm+\int_{\X}\gamma(w_{0})w_{0}\,\de\mm-{}_{H^{-1^{\phantom{A}}}}\!\!\!\!\langle f,w_0\rangle_{\dot{H}^1}
\le
\int_{\X} \nabla w_{0}\cdot\nabla w \, \de\mm +\int_{\X}\gamma(w_{0})w\,\de\mm-{}_{H^{-1^{\phantom{A}}}}\!\!\!\!\langle f,w\rangle_{\dot{H}^1}.
\end{equation}
Because \eqref{eq: ineq in w} holds for arbitrary $ w \in \Lip_{bs}(\X) $ and the r.h.s.\ is purely linear in $w$, it is plain that the only possibility is that 
$$
\int_{\X}\nabla w_{0}\cdot\nabla w \, \de\mm + \int_{\X}\gamma(w_{0})w\,\de\mm-{}_{H^{-1^{\phantom{A}}}}\!\!\!\!\langle f,w\rangle_{\dot{H}^1} = 0 \qquad \forall w \in \Lip_{bs}(\X) .
$$ 
Recalling the discussion below Lemma \ref{lem: approx-above}, this shows that $ \gamma(w_0) \in \duH \cap L^1_{\loc}(\X) $ and $ w_0 \in \dH $ is indeed a solution to $ (-\mathbf{\Delta})w_0+\gamma(w_0)=f $. 

Upon choosing $u=\gamma(w_0)$, we have thus proved that $u \in H^{-1}(\X) \cap L^{1}_{\loc}(\X)$, $j'(u)\in \dH$ and the identity $u +\mathcal{A}u = f$ holds in $ H^{-1}(\X) $. Because $ f $ is any element of $ H^{-1}(\X) $ and we already know from Proposition \ref{prop: A sub part J} that $ \mathcal{A} $ is monotone, this is equivalent to the fact that $ \mathcal{A} $ is a maximal monotone operator (see, e.g., \cite{BreOp}*{Proposition 2.2}). In particular, since $ \mathcal{A} \subset \partial \mathcal{J} $ and $ \partial \mathcal{J} $ is always maximal monotone, the only possibility is that $  \mathcal{A} = \partial \mathcal{J} $. Finally, the uniqueness of $u$ (and therefore of $w_0$) is a direct consequence of monotonicity.
\end{proof}

Now that we know that $ \mathcal{A} $ is a maximal monotone operator, for any $ \tau>0 $, with every $ f \in H^{-1}(\X) $ we can uniquely associate the solution $u \in \duH \cap L^{1}_{\loc}(\X)$, with $ j'(u)\in \dH $, of the abstract elliptic problem 
\begin{equation}\label{abstr-ell}
  u  - \tau \, \mathbf{\Delta}\!\left( j'(u) \right) = f \qquad \text{in } H^{-1}(\X) .
\end{equation}
In the specific case of the operator $\mathcal{A}$ this is a simple consequence of the above results with $ r \mapsto j(r) $ replaced by $ r \mapsto j(\tau r)/\tau $, but it is actually a more general fact (see again \cite{BreOp}).

Next, we establish a useful \emph{comparison principle} for solutions of \eqref{abstr-ell}, to prove which we take advantage of the following auxiliary result.

\begin{lemma}\label{f-pos}
 Let $ f \in H^{-1}(\X) \cap L^1_{\loc}(\X) $ with $ f \ge 0 $. Then
 \begin{equation*}\label{f-pos-ext}
    {}_{H^{-1^{\phantom{A}}}}\!\!\!\!\langle f, u\rangle_{\dot{H}^1} \ge 0 \qquad \forall u \in \dH : \; u \ge  0 . 
 \end{equation*} 
\end{lemma}
\begin{proof}
Let $ (u_k) \subset H^1_{bs}(\X) \cap L^\infty(\X) $ be the approximating sequence provided by Lemma \ref{lem: approx-above}. Thanks to \eqref{approx-conv}, we have $ u_k \ge 0 $ for all $k \in \N$. Hence, by virtue of the representation formula \eqref{exended-id}, it holds
$$
{}_{H^{-1^{\phantom{A}}}}\!\!\!\!\langle f, u_k \rangle_{\dot{H}^1}=\int_{\X} f u_k \, \de\mm  \ge 0 \qquad \forall k \in \N . 
$$
Passing to the limit as $ k \to \infty $, recalling that $ u_k \to u $ in $ \dH $, yields the claim.
\end{proof}

\begin{proposition}[Comparison principle] \label{posit-pres}
Let $ f , g \in H^{-1}(\X) \cap L^1_{\loc}(\X) $ with $f \ge g$. Let  $u,v \in \duH \cap L^{1}_{\loc}(\X)$, with $ j'(u) , j'(v) \in \dH $, be the solutions of \eqref{abstr-ell} having  right-hand sides $f$ and $g$, respectively. Then $ u \ge v $.
\end{proposition}
\begin{proof}
Taking the difference of the two equations, we end up with
$$
(v-u)  - \tau \, \mathbf{\Delta}\!\left( j'(v) - j'(u) \right) = (g-f) \qquad \text{in } \duH .
$$
Next, we use the test function $ \left( j'(v) - j'(u) \right)^+ $ in the above identity, obtaining 
\begin{equation}\label{ineq-fg}
\begin{aligned}
& \, {}_{H^{-1^{\phantom{A^{A^A}}}}}\!\!\!\!\!\!\!\!\!\!\!\!\left\langle (v-u), \left( j'(v) - j'(u) \right)^+ \right\rangle_{\dot{H}^1} - \tau \, {}_{H^{-1^{\phantom{A^{A^A}}}}}\!\!\!\!\!\!\!\!\!\!\!\!\left\langle \mathbf{\Delta}\!\left( j'(v) - j'(u) \right), \left( j'(v) - j'(u) \right)^+ \right\rangle_{\dot{H}^1}  \\
= & \, {}_{H^{-1^{\phantom{A^{A^A}}}}}\!\!\!\!\!\!\!\!\!\!\!\!\left\langle ( g-f), \left( j'(v) - j'(u) \right)^+ \right\rangle_{\dot{H}^1} \le 0  ,
\end{aligned}
\end{equation}
where the last inequality follows from Lemma \ref{f-pos}. Note that, by virtue of the properties of $|D(\cdot)|$, it is not difficult to check that $ \left( j'(v) - j'(u) \right)^+ \in \dH $ and  
$$
- \, {}_{H^{-1^{\phantom{A^{A^A}}}}}\!\!\!\!\!\!\!\!\!\!\!\!\left\langle \mathbf{\Delta}\!\left( j'(v) - j'(u) \right), \left( j'(v) - j'(u) \right)^+ \right\rangle_{\dot{H}^1} = \int_{ \left\{  j'(v)>j'(u) \right\} } \left| D \!\left( j'(v) - j'(u) \right) \right|^2  \de \mm \ge 0 .
$$
Hence, owing to \eqref{ineq-fg}, we may then deduce that 
$$
{}_{H^{-1^{\phantom{A^{A^A}}}}}\!\!\!\!\!\!\!\!\!\!\!\!\left\langle (v-u), \left( j'(v) - j'(u) \right)^+ \right\rangle_{\dot{H}^1} \le 0 .
$$
Finally, we are in a position to apply Lemma \ref{lem: h int} with the choices $ F=(v-u) $, $w=\left( j'(v) - j'(u) \right)^+$, $ h= (v-u)\left( j'(v) - j'(u) \right)^+$ and $ 0 $ in place of $g$, which ensures in particular that
$$
\int_\X (v-u)\left( j'(v) - j'(u) \right)^+ \de \mm \le 0 ,
$$
and this yields the thesis thanks to the monotonicity properties of $ j' $.
\end{proof}

Next, for every $ u_0 \in H^{-1}(\X) $ and $\tau>0$, we can set up a well-established \emph{implicit Euler scheme} by iteratively solving
\begin{equation}\label{euler}
  u^{(\tau)}_{n+1}  - \tau \, \mathbf{\Delta}\!\left( j'\!\left( u^{(\tau)}_{n+1} \right) \right) = u^{(\tau)}_{n} \qquad \text{in } H^{-1}(\X) , \quad  n \in \N , 
\end{equation}
where $ u^{(\tau)}_0 \coloneqq u_0 $. As usual, it is convenient to introduce the corresponding piecewise-interpolant curve $ u^{(\tau)} : [0,+\infty) \to H^{-1}(\X) $ by
\begin{equation}\label{piecewise}
   u^{(\tau)}(t) \coloneqq u^{(\tau)}_{n} \qquad \text{if } t \in \left[ n\tau , (n+1)\tau \right) .
\end{equation}
We stress that \eqref{euler} is by now referred to as the \emph{minimizing movement method}, and provides the natural discretization of \eqref{eq: intro_nonlinear_diffusion}. The ``convergence'' of such a scheme, as $\tau \to 0^+$, to the semigroup generated by $ \partial \mathcal{J} $ is known to hold in even more general frameworks than Hilbert spaces: see, e.g., \cite{CL} and \cites{JKO98,MS} for Banach and metric settings, respectively. 

\subsection{The gradient flow}\label{GF}

We are finally in the position to state our main result concerning the solvability of \eqref{eq: intro_nonlinear_diffusion} as a gradient flow generated by the functional $ \mathcal{J} $ on $ \duH $, relying on the abstract Br\'ezis-Komura theory in Hilbert spaces. 

\begin{theorem}[Hilbertian gradient flow and main properties] \label{thm: gradient_flow}
Let $\Xdm$ be an infinitesimally Hilbertian metric measure space that satisfies a local-to-global Poincar\'e inequality. Let $ \mathcal{A} $ be the maximal monotone operator defined in \eqref{domA}--\eqref{opA}. Then, for every initial datum $u_0 \in H^{-1}(\X)$, there exists a unique curve 
\begin{equation}\label{prop:u}
u \in C\!\left([0,+\infty); \duH \right) \cap W^{1,2}_{\loc}\!\left((0,+\infty); \duH \right)
\end{equation}
such that $u(0)=u_0$, $u(t) \in \mathcal{D}(\mathcal{A})$ for every $t > 0$, and 
\begin{equation}\label{eq: GF_abstract}
    \frac{\de u}{\de t}(t) + \mathcal{A} u(t) = 0 \qquad \text{in } H^{-1}(\X), \quad \text{for a.e. } t > 0.
\end{equation}

Furthermore, the following additional properties hold: 
\begin{enumerate}
\item The map $t \mapsto \mathcal{J}(u(t))$ is locally absolutely continuous on $(0,+\infty)$, monotonically non-increasing, and satisfies the energy-dissipation identity
\begin{equation*}\label{eq: energy_dissipation}
    \frac{\de}{\de t} \mathcal{J}(u(t)) = - \left\| \frac{\de u}{\de t}(t) \right\|_{H^{-1}}^2 = - \left\| \mathcal{A} u(t) \right\|_{H^{-1}}^2 \qquad \text{for a.e. } t > 0 ;
\end{equation*}

\smallskip
\item The right derivative
$$
u'_{+}(t) \coloneqq \lim_{h \to 0^+}\frac{u(t+h)-u(t)}{h}
$$
exists in $ \duH $ for every $t>0$ and coincides for a.e.\ $t>0$ with $\frac{\de u}{\de t}(t)$;

\smallskip
\item For every bounded Borel set $ B $ the solution $ u \in L^\infty_{\loc}\!\left((0,+\infty) ; L^1(B) \right) $ and satisfies, for all $ t,s>0 $ with $t>s$, the weak formulation
\begin{equation}\label{wf}
\begin{gathered}
   \int_s^t \int_\X u \, \tfrac{\de w}{\de r} \, \de \mm \, \de r  =  \int_s^t \int_\X \nabla \!\left( j'(u) \right) \cdot \nabla w \, \de \mm  \, \de r + \int_\X  u(t) w(t) \, \de \mm - \int_\X u(s) w(s)  \, \de \mm
  \\ \forall w \in W^{1,2}_{\loc}\!\left( (0,+\infty) ; H^1_{bs}(\X) \right) : \; w ,\tfrac{\de w}{\de t} \in L^\infty_{\loc}\!\left( \X \times (0,+\infty) , \mm \otimes \mathcal{L}^1 \right), \, \supp(w) \subset B \times [0,+\infty);
  \end{gathered}
\end{equation}

\smallskip
\item If we let $ \left( u^{(\tau)} \right)_{\tau>0} $ denote the piecewise-interpolant curves as in \eqref{euler}--\eqref{piecewise}, then 
\begin{equation}\label{discrete-conv}
\lim_{\tau \to 0^+} \left\| u^{(\tau)}(t) - u(t) \right\|_{H^{-1}} = 0 \qquad \text{uniformly for } t \in [0,T] , \; \text{for all }  T>0 ;
\end{equation}

\smallskip
\item If $v(t)$ is the solution corresponding to another initial datum $v(0)=v_0\in \duH$, then the $ \duH $-stability estimate
$$
\|u(t)-v(t)\|_{H^{-1}}\le \|u_0-v_0\|_{H^{-1}} \qquad \forall t>0
$$
holds; 

\smallskip
\item If $ u_0 , v_0 \in \duH \cap L^1_{\loc}(\X) $ with $ u_0 \ge v_0 $, then $  u(t) , v(t) \in \duH \cap L^1_{\loc}(\X)  $ with $ u(t) \ge v(t) $ for every $ t>0 $; in particular, if $ u_0 \ge 0 $ then $ u(t) \ge 0 $ for every $t>0$.

\end{enumerate}
\end{theorem}
\begin{proof}
Thanks to Lemma \ref{lem: domJ convex and dense}, Lemma \ref{prop: Jconvlsc}, and Proposition \ref{prop: A=partJ}, we know that $ \mathcal{A} = \partial \mathcal{J}$, where the functional $\mathcal{J}$ defined in \eqref{funct-J} is proper, convex, and lower semicontinuous on the Hilbert space $ \duH $, with dense domain. Hence, the existence of a unique curve $u$ as in \eqref{prop:u}, satisfying \eqref{eq: GF_abstract}, is a consequence of the Br\'ezis-Komura theory of gradient flows generated by maximal monotone operators on Hilbert spaces. In this well-established framework, properties (i), (ii), (iv), and (v) are by now classical; specifically, we refer the reader to \cite{BreOp}*{Theorems 3.1, 3.2, 3.6, and Corollary 4.4}. 

As for property (iii), we can test identity \eqref{eq: GF_abstract} with $ w(t) $, obtaining
\begin{equation}\label{weak-ptwse}
{}_{H^{-1^{\phantom{A^a}}}}\!\!\!\!\!\!\!\!\left\langle \tfrac{\de u}{\de t}(t) , w(t) \right\rangle_{\dot{H}^1} = - 
{}_{H^{-1^{\phantom{A}}}}\!\!\!\!\!\left\langle \mathcal{A}u(t) , w(t) \right\rangle_{\dot{H}^1} = - \int_\X \nabla \!\left( j'(u(t)) \right) \cdot \nabla w(t) \, \de \mm \qquad \text{for a.e. } t>0 .
\end{equation}
Since both $ w $ and $u$ belong to appropriate Sobolev-Bochner spaces with values in $ \dH $ and $ \duH $, respectively, it is a standard fact that $ t \mapsto {}_{H^{-1^{\phantom{A}}}}\!\!\!\!\langle u(t) , w(t) \rangle_{\dot{H}^1}  $ is locally absolutely continuous and 
\begin{equation}\label{prod-rule}
\frac{\de}{\de t} \, {}_{H^{-1^{\phantom{A}}}}\!\!\!\!\langle u(t) , w(t) \rangle_{\dot{H}^1} = {}_{H^{-1^{\phantom{A^a}}}}\!\!\!\!\!\!\!\!\left\langle \tfrac{\de u}{\de t}(t) , w(t) \right\rangle_{\dot{H}^1} + {}_{H^{-1^{\phantom{A^a}}}}\!\!\!\!\!\!\!\!\left\langle u(t) , \tfrac{\de w}{\de t}(t) \right\rangle_{\dot{H}^1} \qquad \text{for a.e. } t>0.
\end{equation}
Now, since $ u(t) \in \mathcal{D}(\mathcal{A}) $ and $ \mathcal{J}(u(t)) $ is non-increasing, it is plain that $ j(u) \in L^\infty_{\loc}\!\left((0,+\infty) ;L^1(\X)\right) $, which implies $ u \in L^\infty_{\loc}\!\left((0,+\infty) ; L^1_{\loc}(\X)\right)$. Hence, the validity of the weak formulation \eqref{wf} is a consequence of integrating \eqref{weak-ptwse}, using \eqref{prod-rule} along with the additional regularity properties of $w$, recalling the identification \eqref{exended-id}.

Finally, let us deal with the comparison principle (vi). Letting $ \left(v^{(\tau)}\right)_{\tau>0} $ denote the piecewise-interpolant curves taking the initial datum $v_0$, by iteratively applying Proposition \ref{posit-pres} we find 
$$
u^{(\tau)}(t) \ge v^{(\tau)}(t) \qquad \forall t>0,  
$$
so that $ u(t) \ge v(t) $ follows from \eqref{discrete-conv}, upon testing with arbitrary nonnegative $ \phi \in \Lip_{bs}(\X) $. The last statement is then a direct consequence of the fact that the solution starting from $ v_0 = 0 $ is $ v=0 $. 
\end{proof}

If the initial datum has nicer additional properties, for instance if it belongs to $ \mathcal{D}(\mathcal{J}) $ or $ \mathcal{D}(\mathcal{A}) $, then one can refine and extend some of the above results (see again \cites{Bre, BreOp}). In this direction, via approximation and truncation arguments to be carried out on \eqref{euler}, it would be possible to show that $ L^p(\X) $ norms are non-increasing, whence $ u_0 \in \duH \cap L^p(\X) \Rightarrow u(t) \in \duH \cap L^p(\X) $ for all $t>0$. For simplicity, here we have limited ourselves to stating only the main results holding under the mere assumption $ u_0 \in \duH $.

\section{Note on finite-measure spaces and possible generalizations}\label{note}

We conclude by briefly addressing the case when $ \mm(\X) < +\infty $, where our gradient-flow construction cannot be used as such and needs some careful technical modifications. This is somehow related to the abstract construction developed in \cite{AMS}*{Section 3}.

\smallskip
\noindent\textbf{Why the approach fails on finite-measure spaces and remedies.} If the total measure of $ \X $ is \emph{finite}, then there is no hope for the local-to-global Poincar\'e inequality \eqref{eq: locglobPoin} to be satisfied. Indeed, if $ \mm(\X)<+\infty $, then \emph{constant functions} belong to $ H^1(\X) \subset \dH$, which clearly prevents the validity of \eqref{eq: locglobPoin}. 
A natural remedy in order to avoid constants and bypass \eqref{eq: locglobPoin} consists in working with \emph{zero-mean} functions, that is, functions $ u \in \dH $ such that $ \int_\X u \, \de \mm = 0 $. In this setting, it still makes sense to require a global version of \eqref{eq: locglobPoin} \emph{restricted} to such functions, which amounts to 
\begin{equation}\label{zero-mean-poinc}
     \int_{\X} \left| u-\overline{u} \right|^2 \de\mm\le C \int_{\X}|Du|^2 \, \de\mm \quad \forall u\in \dH, \qquad \text{where} \quad \overline{u} \coloneqq \frac{ \int_{\X} u \, \de \mm }{\mm(\X)} . 
\end{equation}
Note that the validity of \eqref{zero-mean-poinc}, even restricted to $ u \in \Lip_{bs}(\X) $, actually entails $ \dH = H^1(\X)$. 
Classical examples where \eqref{zero-mean-poinc} is known to hold are (connected) \emph{compact Riemannian manifolds} and the \emph{Gaussian space} $ \Xdm = \left(\R,|\cdot|, \exp\!{\left(-x^2\right)} \, \de x \right) $. In fact, under this inequality, the space of $ \dH $ functions with zero mean becomes Hilbert---upon tacitly assuming the infinitesimal Hilbertian property---and hence one may reproduce the theory developed in Sections \ref{sec:prel} and \ref{sec:GF} by replacing $ \dH  $ and $ \duH $ with such a restricted space and its dual, respectively. Note that some technical adjustments are however necessary. For instance, since $ u $ being a zero-mean function does not imply that $ j'(u) $ is, the definition of the operator $ \mathcal{A}u $ should be modified by requiring that the projection of $ j'(u) $ onto the $ L^2(\X) $ subspace of zero-mean functions belongs to $ \dH $. Also, in order to deal with initial data $ u_0 $ that \emph{do not have} zero mean, a typical workaround consists in taking $ \tilde{u}_0 \coloneqq u_0 - \overline{u}_0 $ and applying the theory for zero-mean data to the ``translated'' functional $ \tilde{j}(v) \coloneqq j(v+\overline{u}_0) $---see the analogy with \cite{AMS}*{Formula (3.42)}---obtaining a gradient-flow solution to
\begin{equation*}
    \begin{cases}
        \displaystyle \frac{\de v}{\de t}(t) = \mathbf{\Delta} \Big(\tilde{j}'(v(t))\Big)  \quad \text{for a.e. } t>0 , \\
        v(0) = \tilde{u}_0 .
    \end{cases}
\end{equation*}
One can then undo the change of variables $ u = v+\overline{u}_0 $ to obtain a solution to the original Cauchy problem. It is plain that the properties $ \tilde{j}(0) = \tilde{j}'(0) = 0 $ need not hold anymore, but this is actually not an issue thanks to the global finiteness of the measure. 

\smallskip
\noindent\textbf{Comparisons with \cite{AMS,Ch} and further possible generalizations.} Abstract nonlinear evolution equations of diffusion type, on metric measure spaces, have been investigated by Ambrosio, Mondino, and Savar\'e in \cite{AMS}*{Chapter I, Theorem 3.4}, where the authors also rely on a careful adaptation of the Hilbertian gradient-flow approach of \cite{Bre}. On the one hand, the theory developed there is more general than ours, encompassing equations of the form $ \frac{\de u}{\de t} = -\mathcal{L} \!\left( j'(u) \right) $, where $ \mathcal{L} $ is the linear monotone operator induced by a general symmetric Dirichlet form over $ L^2(\X) $, which includes as a particular case the Cheeger energy \eqref{cheeger}. Moreover, no local-to-global Poincar\'e-type inequality such as \eqref{eq: locglobPoin} is required; the price to pay is that the Hilbert space in which the abstract evolution must be set, namely the analogue of $ H^{-1}(\X) $, can no longer be obtained as the dual of a ``proper'' Sobolev space like $ \dH $. Roughly speaking, this is due to the fact that the Cheeger energy is not guaranteed to be a norm when \eqref{eq: locglobPoin} fails or, equivalently, the closure of $ \Lip_{bs}(\X) $ w.r.t.\ $ \Ch(\cdot) $ is no longer a function space. One of the main contributions of \cite{AMS}---see in particular Subsection $3.2$ there---is a technically involved construction that overcomes these issues by considering  \emph{quotient spaces}, identifying the correct Hilbert space as the dual of an appropriate \emph{abstract completion} that allows them to get rid of the kernel of the Dirichlet form. Even though developed on a much more abstract level, there are many analogies with the workaround explained in the previous paragraph to remove constants. On the other hand, however, the generality of the setting considered in \cite{AMS} forces the authors to assume that $ | j'(u) | $ is bounded above and below by $ |u| $ up to constants, thus leaving out genuine nonlinearities such as $ u^m $ (although some extensions are possible according to \cite{AMS}*{Theorem 3.7}), which instead fit into our framework. 

It is therefore natural to ask whether the Hilbertian gradient-flow theory of \cite{AMS} can be further generalized to encompass the full class of nonlinearities considered here, while removing or weakening some of our structural assumptions, especially the local-to-global Poincar\'e inequality and the strict monotonicity of $j'$. After the present paper was submitted to a journal, a related preprint by Chang \cite{Ch} appeared on arXiv. There, well-posedness is established for the porous medium and fast diffusion equations on locally compact metric measure spaces endowed with a general symmetric Dirichlet form, including nonlocal forms (which we do not cover). The approach therein relies on the extended Dirichlet space and on time discretization, and requires the initial data to be in $L^{m+1}$. By contrast, our framework treats a broader class of nonlinearities through a Hilbertian gradient-flow formulation, allowing for arbitrary initial data in $H^{-1}$, under the infinitesimal Hilbertianity and local-to-global Poincar\'e hypotheses. In particular, we do not make any local compactness assumption.

\vspace{2.5mm}

\paragraph{\em\bfseries Acknowledgments}
The research of the authors has been partially funded by the GNAMPA group (INdAM -- Istituto Nazionale di Alta Matematica, Italy). Specifically, NDP has been supported by the INdAM-GNAMPA Project 2026 ``Geometria di spazi di misure: distanze di Wasserstein, loro varianti e applicazioni'' (Geometry of measure spaces: Wasserstein distances, their variants and applications), whereas MM has been supported by the INdAM-GNAMPA Project 2026 ``Optimization problems and geometrical and qualitative aspects of PDEs''. Both authors have also been supported by the INdAM-GNAMPA Project 2025 ``Propriet\`a qualitative e regolarizzanti di equazioni ellittiche e paraboliche'' (Qualitative and regularizing properties of elliptic and parabolic equations).

\end{document}